\documentclass[aop]{imsart}

\usepackage{amsthm,amsmath,amsfonts,amssymb}
\usepackage[numbers]{natbib}
\usepackage[colorlinks,linkcolor=blue,citecolor=blue,urlcolor=blue]{hyperref}
\usepackage{graphicx}
\usepackage{bbm}

\startlocaldefs
\makeatletter\def\journal@name{}\makeatother
\theoremstyle{plain}
\newtheorem{theorem}{Theorem}
\newtheorem{proposition}[theorem]{Proposition}
\newtheorem{lemma}[theorem]{Lemma}
\newtheorem{corollary}[theorem]{Corollary}
\theoremstyle{definition}
\newtheorem{remark}[theorem]{Remark}
\newcommand{\E}{\mathbb{E}}
\newcommand{\R}{\mathbb{R}}
\newcommand{\eps}{\varepsilon}
\DeclareMathOperator{\diag}{diag}
\endlocaldefs

\begin{document}

\begin{frontmatter}
\title{On the number of equilibria of random recurrent neural networks}
\runtitle{Equilibria of random recurrent neural networks}

\begin{aug}
\author[A]{\fnms{Jonathan}~\snm{Touboul}\ead[label=e1]{jtouboul@brandeis.edu}}
\address[A]{Department of Mathematics and Volen National Center for Complex Systems, \\Brandeis University\printead[presep={,\ }]{e1}}
\end{aug}

\begin{abstract}
We study the expected number of equilibria of the random recurrent neural network $\dot x=-x+JS(x)$, where $x\in\R^n$, $J$ has i.i.d.\ Gaussian entries of variance $\sigma^2/n$ and $S$ is a smooth bounded function with $S(0)=0$ and $S'(0)=1$. When $S$ is a sigmoid, it was shown that the origin loses stability at $\sigma=1$ and the dynamics become chaotic. An exponential number of equilibria was predicted to emerge at this transition, but there is a discrepancy in the literature on the rate. We study this problem mathematically here and show that the expected number of equilibria away from the origin grows as $e^{n\Sigma(\sigma)}$, where the \emph{complexity} $\Sigma$ is defined through a variational problem over probability densities. The proof combines the Kac--Rice formula with a new result on the second moment and self-averaging properties of the determinant of some Gaussian matrices. This allows us to classify the complexity as a function of the behavior of $S$ at the origin near the transition $\sigma=1$: if $S''(0)=0$ and $S'''(0)<0$, the complexity near the origin is $(2/3)^4(\sigma-1)^3+O((\sigma-1)^4)$ for $\sigma>1$, when $S''(0)\neq0$ and $D=-8S'''(0)-7S''(0)^2>0$, the complexity near the origin is $S''(0)^2(\sigma-1)^2/D+O((\sigma-1)^3)$, and when $D<0$ equilibria proliferate before $\sigma=1$. Furthermore, in the first situation and when $S$ is a sigmoid with $|S'|\le1$ globally, the cubic law is valid for the count of all equilibria (and not only locally around the origin), which proves the result obtained by Stubenrauch and colleagues for $S=\tanh$ and shows its universality. 
\end{abstract}



\end{frontmatter}

\sloppy
\section{Introduction}

We study here the number of equilibria of a classical random recurrent neural network of the type 
\[\dot x_i=-x_i+\sum_{j=1}^n J_{ij} S(x_j)\]
where $x=(x_1,\cdots x_n) \in \R^n$, $J_{ij}$ are i.i.d. random variables and $S$ is a smooth function, or equivalently, the number 
of zeros of the associated vector field. Counting zeros of such 
random functions has a long history in mathematics and physics. The first contributions on which this paper relies are due to Marc Kac~\cite{Kac}, 
who, in 1943, computed the expected number of real roots of a random polynomial. Independently and around the same time, Stephen Rice~\cite{Rice} 
estimated in 1945 the expected number of level crossings of a Gaussian signal. Our work relies on the formula they both established, now known as 
the Kac--Rice formula, that expresses the expected number of zeros of a random function $f(x)$ as the integral over $x$ of the probability density 
of $f$ at $0$ multiplied by the expectation of the absolute value of the determinant of the Jacobian of $f$ at $x$ conditional to $f(x)=0$. These 
works were very influential, and their applications are wide-ranging. In particular, relevant to this paper, the formula was soon generalized to 
several dimensions, with applications for counting the maxima of a random surface~\cite{LH}, and this theory has been particularly fruitful in the 
study of large random systems, particularly for spin glass theory. The first contribution along these lines dates back to the early 1980s, where 
the Kac--Rice formula was used to estimate the number of solutions of the mean-field equations of the Sherrington--Kirkpatrick model~\cite{BM80}.
In that work, the authors find that this number grows exponentially with the size of the system, and the growth rate, called the \emph{complexity}, has since 
 become a central description of disordered systems.

While compact and elegant, the Kac--Rice formula is very challenging to estimate rigorously, and for a long time these computations 
faced important difficulties in estimating the absolute value of the determinant~\cite{Kurchan}. Progress in random matrices allowed to 
overcome some of these difficulties. In particular, Yan Fyodorov~\cite{Fyodorov04} observed that, for a Gaussian random potential 
(or energy) landscape which is 
isotropic, the Hessian at a critical point is a shifted matrix of the Gaussian orthogonal ensemble. This major observation connected the
 count of the number of fixed points with random matrix theory, opening the way to using new results in that domain~\cite{BD,FW07}. 
 This approach was further mathematically developed for gradient systems that are isotropic~\cite{ABC,AB}. These remarkable 
 works led to the development of the rigorous theory of landscape complexity~\cite{Subag,BBM,BBM2,BMMN}. 

The problem we study here, along with many other systems of interest, is not a gradient flow, and thus has no landscape. 
For a dynamical system of type $\dot x=F(x)$ with a smooth random vector field $F$, the Jacobian matrix is typically not 
symmetric. Classical systems where these questions arise are large ecosystems with random interactions studied by R. May 
in~\cite{May}. May was interested in the stability of these systems, so he focused on linear systems, and did not address 
the phenomena happening after the ecosystem lost stability. Fyodorov and Khoruzhenko~\cite{FK} 
formulated and answered this question for a class of systems $\dot x=-\mu x+f(x)$ in $\R^n$, where $f$
is a homogeneous and isotropic Gaussian field. Using the Kac--Rice formula and exploiting the symmetries in the system, they found that
the expected number of equilibria transitioned from a finite number when $\mu$ is above a critical value $\mu_c$ to an exponentially large
number of fixed points, growing as $e^{n\Sigma_{\rm tot}(m)}$ for $m=\mu/\mu_c<1$, and they estimated, using random matrix theory and exploiting the
symmetries of the system, that
\begin{equation}\label{eq:FKintro}
\Sigma_{\rm tot}(m)=\tfrac12(m^2-1)-\log m.
\end{equation}
This led to the conclusion that, at the instability that May observed, a proliferation of equilibria emerged. From the technical viewpoint, 
isotropy in the model plays the same role as in the gradient case: it implies that the field and its Jacobian are independent, and 
allows expressing the count of the number of fixed points as an expected absolute determinant of a matrix of a well-known family, 
in that case from the real elliptic Ginibre ensemble; see also~\cite{CKLP,Fyodorov16,Garcia,BFK,LF,Kivimae}, and~\cite{FPRU,LLR} for recent replica computations.

The systems with random interactions that arise in neuroscience or machine learning do not have this structure. Models of this class,
introduced by Amari~\cite{Amari} and Sompolinsky, Crisanti and Sommers~\cite{SCS}, describe a network of $n$ neurons 
with heterogeneous connectivity as:
\begin{equation}\label{eq:model}
\dot x_i=-x_i+\sum_{j=1}^n J_{ij} S(x_j),\qquad x\in\R^n,
\end{equation}
where $S$ is a smooth sigmoid with $S(0)=0$ and, by convention (that is, up to a scaling of the $J_{ij}$), $S'(0)=1$. The coefficients $J_{ij}$ are i.i.d.\ centered Gaussian random variables with variance $\sigma^2/n$ (for simplicity, this dynamics is written $\dot x = -x +JS(x)$). This model shows a sharp transition at $\sigma=1$, between a trivial behavior for $\sigma<1$ where trajectories converge to the origin
and a chaotic regime for $\sigma>1$~\cite{SCS} that has been used as a model for the irregular activity of cortical circuits. 
The transition has also been reported to be relevant for coding and learning, as 
near the transition, these recurrent networks both show long memory of the input they receive and feature a wide repertoire of
responses, which was also leveraged for machine learning applications~\cite{BN,TA,Jaeger,MNM,SA}. In these systems, it was argued that
a powerful framework to understand recurrent neural networks dynamics was to characterize their
fixed points, slow points, and the linearized dynamics around them~\cite{SB,Vyas}. This further motivates the analysis of the number and the location of the equilibria 
of~\eqref{eq:model}. This task has however proven particularly complex. In particular, since $x\mapsto JS(x)$ is neither homogeneous 
nor isotropic, usual methods failed to apply here. And indeed, the variance of that Gaussian field both depends on $x$ and is correlated 
with its Jacobian $JD_x$, where $D_x=\mathrm{diag}(S'(x_i))$. This is why this particular model was considered ``not easily amenable to a 
rigorous analysis'' in~\cite{FK}, and again in~\cite{FFI}. With non mathematically rigorous approaches, the equilibria of~\eqref{eq:model} were 
first studied in~\cite{WT}, where the Kac--Rice formula was used to argue that the number of fixed points grows exponentially beyond $\sigma=1$, 
but the estimate of the growth rate near the transition we derived there contains an error. The correct result was derived very recently by Stubenrauch and collaborators~\cite{Stubenrauch}, who used the Kac--Rice formula, a saddle-point computation, determinant self-averaging and a replica calculation, 
and found a cubic behavior $(\frac23)^4(\sigma-1)^3$.

The topic of this paper is to provide a mathematically rigorous derivation of the complexity of~\eqref{eq:model}. We use the Kac--Rice formula, 
and express it as a variational problem over probability densities, formalizing the saddle point method used in physics and, in this model, in~\cite{Stubenrauch}. Among the difficulties 
pointed out regarding the problem in~\cite{FK,FFI} are the absence of symmetry of the Jacobian and its dependence on $x$. Here, we bypass
these difficulties by estimating the determinant directly using the particular form of the Jacobian as an affine transformation of a Gaussian matrix
through a result valid for every $n$ which proves a self-averaging property and derives an exponential equivalent, without requiring any information on the limiting 
spectrum of the Jacobian. This new method should thus open the way to study other models where the Jacobian has a similar form, such as
systems with low-rank structure~\cite{MO}, population structure~\cite{RA,ASS}, external inputs~\cite{Stubenrauch}, or for the generalized 
Lotka--Volterra equations with uncorrelated interactions~\cite{Ros1}. 

With this formula, we can then express the complexity coefficient as the supremum of a function depending on a measure. The rest of the results
estimate upper and lower bounds of the complexity by considering various choices of measures or controlling the distance to the maximum. This
allows us to obtain a sharp estimate near the transition with a complexity away from the origin equal to $(\frac23)^4(\sigma-1)^3$ up to an error of order $(\sigma-1)^4$,  for every sigmoid with $|S'|\le1$ and $S''(0)=0, \;S'''(0)<0$ (Theorem~\ref{thm:sharp}), which confirms the estimate in~\cite{Stubenrauch}. 
The same methods allow estimating the number of fixed points around the origin when $S''(0)$ is non-zero or $S'''(0)>0$, where we find, depending on the relationships between the second and third derivatives at the origin, that the complexity is proportional to $(\sigma-1)^2$ near the transition, or 
that the number of fixed points is exponentially large before the loss of stability of the origin (for $\sigma<1$). 

\subsection{Model and notation}

We consider the random recurrent neural network given by 
\[\dot{x}_i=-x_i+\sum_{j}J_{ij}S(x_j)\]
where $x\in\R^n$, $S:\R\to\R$ is a smooth function and $J=(J_{ij})_{1\le i,j\le n}$ have i.i.d.\ $\mathcal N(0,\sigma^2/n)$ entries. The equilibria of the system are the solutions of the random equations:
\[x_i=\sum_{j=1}^n J_{ij}S(x_j),\]
written in vector form as:
\begin{equation}\label{eq:fp}
x=JS(x),\qquad x\in\R^n,
\end{equation}
where $S(x)$ for $x=(x_1,\cdots, x_n) \in \R^n$ is the vector with components $S(x_i)$.  

\paragraph{Assumptions (A)} Throughout the paper, we assume that $S$ is a regular sigmoidal function (at least $C^2(\R)$), $L$-Lipschitz-continuous (with $L:=\|S'\|_\infty<\infty$), bounded and with $S(0)=0$, $S(x)\neq0$ for $x\neq 0$, $S^2$ attains its supremum on a set of Lebesgue measure zero, and that $S'(0)=1$ (which, up to adjusting $\sigma$, amounts to assuming that $S'(0)\neq 0$).

\paragraph{Assumptions (A')} We will also repeatedly assume, in addition to \textbf{(A)}, that $L=1$. In that case, we have $|S(x)|\le|x|$ for all $x$, and also $S''(0)=0$.

\medskip 
Under these assumptions, the origin is always a solution of~\eqref{eq:fp} and it is not degenerate. The rest of the assumptions are made to avoid degeneracies in the random field and ensure proper application of the Kac--Rice theory. Even under these assumptions, a number of quantities will become degenerate at the origin, and we will concentrate on counting the number of equilibria outside of the neighborhood of the origin, noted:
\[
N_n(\delta)=\#\{x\in\R^n:\ x=JS(x),\ q_n(x)\ge\delta\}
\]
with $q_n(x)=\frac1n \sum_{i=1}^n S(x_i)^2$ for $x\in \R^n$ and $\delta>0$.

We will use the Kac--Rice formula to estimate asymptotically this number. If $N_n(\mathcal B)$ denotes the number of solutions in the 
Borel set $\mathcal B\subset \R^d$ of the equation $f(x)=0$ for $f:U\subset \R^d{}\to{} \R^d$ a random field satisfying appropriate assumptions, 
the Kac--Rice formula stipulates that:
\begin{equation}\label{eq:KacRiceIntro}
\E[N_n(\mathcal B)] = \int_{\mathcal B} \E[\vert \det J_f(x)\vert \big| f(x)=0] p_{f(x)}(0)\,dx 
\end{equation}
where $J_f(x)$ is the Jacobian at $x$ and $p_{f(x)}(0)$ is the density at $0$ of the random variable $f(x)$. In the problem at hand, 
the Jacobian determinant is $|\det(-I+JD_x)|$ conditional on $JS(x)=x$, where $D_x=\diag(S'(x_i))$ is the derivative of $x\mapsto S(x)$, 
and the density is that of a Gaussian vector $JS(x)$. 

Typical divergence of these numbers arises at an exponential scale when $n$ goes to infinity, and along with most works in the domain we 
will be interested in the behavior of the exponential rate $\frac 1 n \log \E[N_n(\mathcal B)]$. This justifies the introduction of the following 
quantities that will be useful in all our formulae.
\begin{itemize}
\item The vector $JS(x)$ is a centered Gaussian random variable with covariance $\E[JS(x)S(x)^T J^T]=\frac{\sigma^2}{n} \Vert S(x)\Vert^2 I = \sigma^2q_n(x)\,I$. Writing, for a probability measure $\nu$ on $\R$,  $q(\nu)=\int S^2(y)d\nu(y)$ and $m_2(\nu)=\int y^2d\nu(y)$, {and $\hat{\mu}_n^x=\frac1n\sum_{i=1}^n\delta_{x_i}$ for the empirical measure of the coordinates of $x$,} the density of the vector $JS(x)$ at $x$ is therefore given by
\[\frac{1}{\sqrt{2\pi\sigma^2q(\hat{\mu}_n^x)}^n} \exp\left (\frac{-n\,m_2(\hat{\mu}_n^x)}{2\sigma^2q(\hat{\mu}_n^x)}\right).\]
\item For the determinant, we show in Section~\ref{sec:KR} that the conditional expectation of the determinant grows like
$e^{n\Phi(\hat{\mu}_n^x)}$ at leading exponential order, with
\begin{equation}\label{eq:Phi}
\Phi(\nu)=\max_{0\le\tau\le\sigma^2}\Big[\frac12\int\log\big(1+\tau S'(y)^2\big)\nu(dy)-\frac{\tau}{2\sigma^2}\Big].
\end{equation}
\item Finally, grouping the points according to the distribution of their coordinates, when distributed according to $\nu$, will contribute a factor 
$e^{nH(\nu)+o(n)}$ according to Lebesgue's measure, where $H(\nu)=-\int\nu\log\nu$ is the differential entropy. 
\end{itemize}
Therefore, at this level of heuristics, configurations $x\in\R^n$ with empirical measure $\hat{\mu}_n^x$ close to a measure $\nu$ contribute approximately a factor $e^{nF(\nu)}$ to the expected number of equilibria, with
$F(\nu)=H(\nu)-\frac12\log(2\pi\sigma^2q(\nu))-\frac{m_2(\nu)}{2\sigma^2q(\nu)}+\Phi(\nu)$, and one expects the growth rate to be
the supremum of $F$. Since $\Phi$ is defined as a supremum with respect to a variable $\tau$, we will keep {$\tau$} free\footnote{The maximum over $\tau\ge0$ is attained in $[0,\sigma^2]$, since the derivative in $\tau$ of the last two terms is at most
$\frac12(\frac1\tau-\frac1{\sigma^2})$.}, and define:
\begin{equation}\label{eq:F}
\begin{aligned}
F(\nu,\tau)&=H(\nu)-\frac12\log\big(2\pi\sigma^2q(\nu)\big)-\frac{m_2(\nu)}{2\sigma^2q(\nu)}+\frac12\int\log(1+\tau S'^2)d\nu-\frac\tau{2\sigma^2},\\
F(\nu)&=\max_{\tau\ge0}F(\nu,\tau).
\end{aligned}
\end{equation}
Since $N_n(\delta)$ counts the equilibria with $q_n(x)\ge\delta$, the corresponding
\emph{complexity} is
\begin{equation}\label{eq:Sigma}
\Sigma_\delta(\sigma)=\sup_{\nu \in \mathcal P_2(\R);\;q(\nu)\ge\delta} F(\nu),\qquad\Sigma(\sigma)=\sup_{\delta>0}\Sigma_\delta(\sigma){,}
\end{equation}
where $\mathcal P_2(\R)$ is the set of probability measures with finite second moment (with the convention that $F(\nu)=-\infty$ when $\nu$ is not absolutely continuous with respect to Lebesgue's measure).

\subsection{Summary of the main results}\label{sec:summary}

With these notations in mind, we are able to express our main results as follows. 

\begin{theorem}\label{thm:A}
Assume \textbf{(A)} and let $\bar s=\sup_yS(y)^2$. For every $\sigma>0$ and every $\delta\in(0,\bar s)$,
\[
\lim_{n\to\infty}\frac1n\log\E [N_n(\delta)]\ =\ \Sigma_\delta(\sigma),
\]
(and of course $N_n(\delta)=0$ for $\delta>\bar s$). For $0<q<\bar s$ and $\tau\ge0$, the supremum of $F(\cdot,\tau)$ for $\nu$ with $q(\nu)=q$ is reached at 
$\nu(y)\propto\sqrt{1+\tau S'(y)^2}\,\exp\!\big(-\frac{y^2}{2\sigma^2q}-\lambda S(y)^2\big)$, for some $\lambda\in\R$ depending on $q$ and $\tau$.
\end{theorem}

Of note, the rate $\Sigma_\delta(\sigma)$ is a non-increasing function of $\delta$, and may be negative, in which case the expected number of equilibria with $q_n\ge\delta$ is exponentially small.

\begin{corollary}\label{cor:kappa}
Under assumptions \textbf{(A$'$)}, for all $\delta>0$, we have:
\[\Sigma_\delta(\sigma)\le\begin{cases} \kappa(\sigma) & \sigma\ge1\\
-\kappa(\sigma) & \sigma\le1
\end{cases}\] 
with $\kappa(\sigma)=\log\sigma-\frac12+\frac1{2\sigma^2}$. 
In particular, for $\sigma<1$ and every $\delta>0$, there is an exponentially small expected number of fixed points away from $0$:
\[
\E [N_n(\delta)]\le e^{-n\kappa(\sigma)+o(n)}.
\]
\end{corollary}

\begin{figure}
\centerline{\includegraphics[width=.6\textwidth]{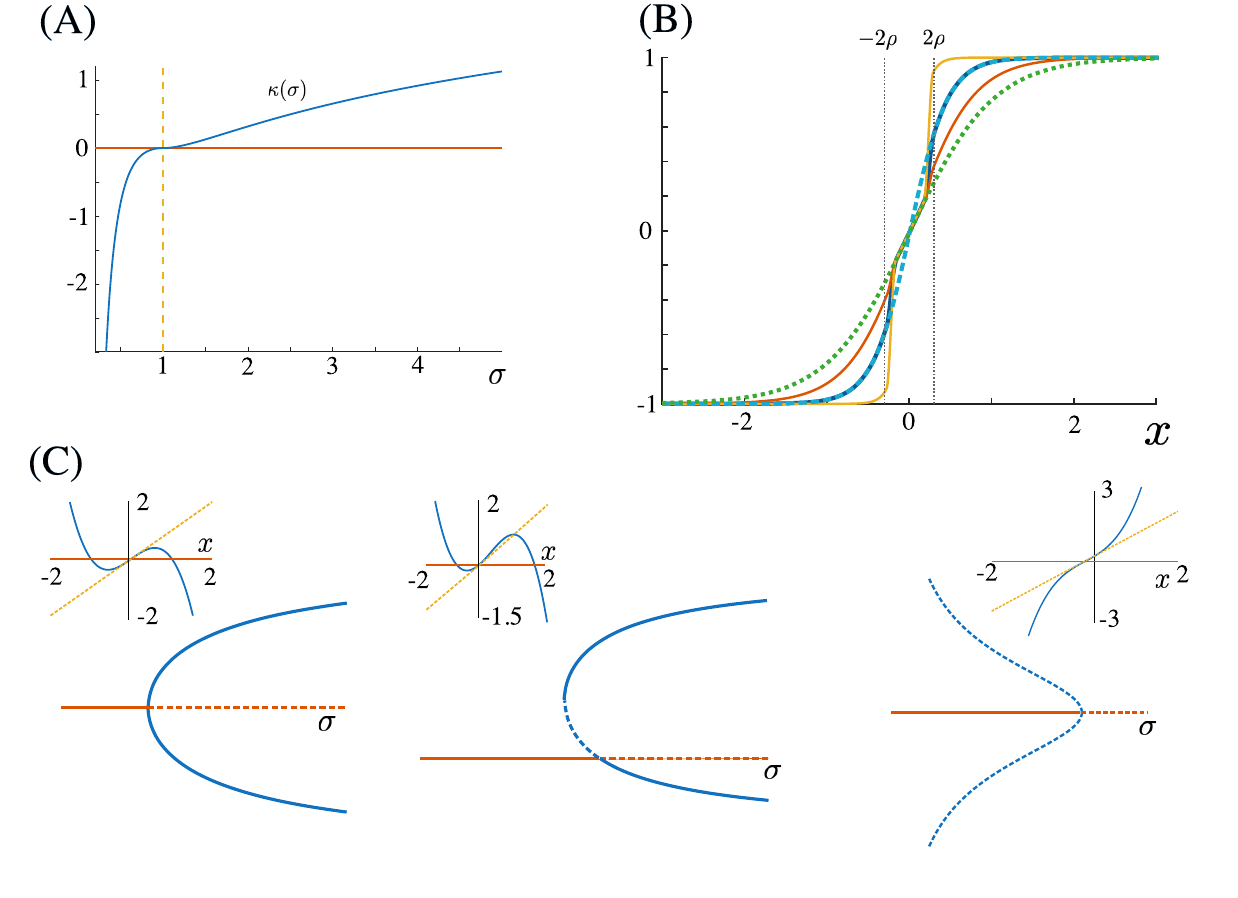}}
\caption{(A) Upper bound of the complexity derived in {Corollary}~\ref{cor:kappa}{: $\kappa(\sigma)$ for $\sigma\ge1$ and $-\kappa(\sigma)$ for $\sigma\le1$}. (B) Family of functions proposed for which the local complexity can be distinct from the global complexity, with  $\rho=0.15$ and $L=2.2$ (blue sigmoid: $S_{\rho,L}(x)$, interpolating between the light blue dashed line $\tanh(Lx)$ outside of $(-2\rho,2\rho)$ and the green dotted line $\tanh(x)$ inside $(-\rho,\rho)$). Analogs for $L= 1.4$ (red) and $L=5.5$ (yellow) are also represented. (C) Examples of functions $S(x)$ in the three cases of Theorem~\ref{thm:shape} (inset) and the associated solutions of the scalar {equation} $x=\sigma S(x)$ as a function of $\sigma$, for $S(x)=x+s_2x^2+s_3x^3$ with $s_2=0, s_3=-1$ (left, case (i)), $s_2=1, s_3=-1$ (middle, $\Delta=5$: case (ii)), and $s_2=0,s_3=1$ (right, $\Delta=-12$: case (iii)). }
\label{fig:Figure}
\end{figure}

The complexity {upper bound} $\textrm{sign}(\sigma -1) \kappa(\sigma)$ is depicted in Figure~\ref{fig:Figure}(A). 

At this level of generality, we {cannot} refine the complexity estimates, but in the neighborhood of the transition $\sigma=1$, rates can be estimated asymptotically as we show in the {next three} results. 
\begin{theorem}\label{thm:sharp}
We assume that \textbf{(A$'$)} {holds}, that $S\in C^8$ near $0$, and that $a:=-S'''(0)/6>0$. Let $\sigma=1+\eps$. There are $\eps_0>0$ and $C<\infty$, depending only on $S$, such that for $0<\eps\le\eps_0$ and every $0<\delta<\eps/(9a)$,
\[
\Big|\Sigma_\delta(1+\eps)-\big(\tfrac23\big)^4\eps^3\Big|\ \le\ C\eps^4 .
\]
\end{theorem}
Of course, by Theorem~\ref{thm:A}, the limit of $\frac1n\log\E[N_n(\delta)]$ and $\Sigma(1+\eps)=\sup_{\delta>0}\Sigma_\delta(1+\eps)$ {satisfy} the same estimates. This confirms the complexity derived in~\cite{Stubenrauch} for $S=\tanh$, and shows that this estimate is universal and does not depend on the choice of $S$ (beyond what is assumed).

We further extend the results to sigmoids that do not satisfy the assumptions of Theorem~\ref{thm:sharp}. The global assumptions on $S$ in Theorem~\ref{thm:sharp} were made to ensure that no equilibria arise away from the origin before it loses stability. The Kac--Rice formula allows, however, computing the expected number of equilibria within prescribed regions in the phase space. This allows us to propose a classification of the complexity of the system near the origin, i.e.\ the exponential rate of $N_n(\delta,r)=\#\{x\in\R^n:\ x=JS(x),\ \delta\le q_n(x)\le r\}$, as a function of the behavior of $S$ at $0$ (Theorem~\ref{thm:shape}). It also allows us to more finely locate the equilibria in shells of the phase space by estimating the exponential rate of $N_n(\eps b_1,\eps b_2)$ near the transition, for $\eps=\sigma-1>0$ (Theorem~\ref{thm:local-profile}).

\begin{theorem}\label{thm:shape}
We assume that assumptions \textbf{(A)} hold and that $S\in C^8$ near $0$. We write $S(y)=y+s_2y^2+s_3y^3+O(y^4)$, and define $\Delta=-12s_3-7s_2^2$.
We are interested in the complexity near the transition, at $\sigma=1+\eps$, with $\eps$ small.  

There is a constant $C<\infty$, depending only on $S$, such that:
\begin{enumerate}
\item[(i)] If $s_2=0$ and $s_3<0$:  there exists $r_0>0$ such that for every $r\in(0,r_0]$ there exists
$\eps_0>0$, such that for all $0<\eps \le\eps_0$ and any $0<\delta<\eps/(9\vert s_3\vert)$,
\[
\Big|\lim_{n\to\infty}\frac1n\log\E[N_n(\delta,r)]-\big(\tfrac23\big)^4\eps^3\Big|\ \le\ C\eps^4.
\]
\item[(ii)] If $s_2\neq0$ and $\Delta>0$: there exists $r_0>0$ such that for every $r\in(0,r_0]$, there exists
$\eps_0>0$, such that for all $0<\eps \le\eps_0$ and for all $0<\delta<\eps/\Delta$,
\[
\Big|\lim_{n\to\infty}\frac1n\log\E[N_n(\delta,r)]-\frac{s_2^2}{\Delta}\,\eps^2\Big|\ \le\ C\eps^3.
\]
\item[(iii)] If $\Delta<0$, there exists $\eps_0>0$ such that $\Sigma(\sigma)>0$ for all $\sigma$ such that $|\sigma-1|<\eps_0$. In particular, fixed points proliferate exponentially fast before $\sigma=1$.
\end{enumerate}
Moreover, in cases (i) and (ii), fixed points near the origin are exponentially rare below the transition, for $\sigma=1-\eta$. There exists $r_0>0$ such that for every
$r\in(0,r_0]$ there exists $\eps_0>0$, such that for all $0<\eta\le\eps_0$ and all $0<\delta<r$,
\[
\limsup_{n\to\infty}\frac1n\log\E[N_n(\delta,r)]\ \le\ -\eta^2/C.
\]
\end{theorem}

\medskip
As for the location of equilibria near the origin, we prove the following:
\begin{theorem}\label{thm:local-profile}
Assume \textbf{(A)}, $S\in C^8$ near $0$ and $\sigma=1+\eps$, in case (i) or (ii) of Theorem~\ref{thm:shape}. Define the exponent $k$ and the profile $p$ by
\begin{equation}\label{eq:profile}
\begin{aligned}
&\text{(i)}\ s_2=0,\,s_3<0: && k=3, && p(b)=12a^2b^2(1-3ab), && b_c=\tfrac1{3a}, && b_m=\tfrac2{9a};\\
&\text{(ii)}\ s_2\ne0,\,\Delta>0: && k=2, && p(b)=s_2^2b\big(1-\tfrac\Delta4b\big), && b_c=\tfrac4\Delta, && b_m=\tfrac2\Delta ,
\end{aligned}
\end{equation}
where $a=-s_3$, so that $p$ is positive on $(0,b_c)$, negative on $(b_c,\infty)$ and maximal at $b_m$.
\begin{enumerate}
\item[(a)] For all $0<b_1<b_2$ with $b_1<b_c$, as $\eps\downarrow0$,
\[
\lim_{n\to\infty}\frac1n\log\E\big[N_n(b_1\eps,b_2\eps)\big]=\eps^k\max_{b_1\le b\le b_2}p(b)+O(\eps^{k+1}) .
\]
\item[(b)] For every $\vartheta>b_c$, there are $r_0>0$ and $c>0$ such that, for $\eps$ small enough and all $r\in(\vartheta\eps,r_0]$,
\[
\lim_{n\to\infty}\frac1n\log\E\big[N_n(\vartheta\eps,r)\big]\ \le\ -c\,\eps^2 .
\]
\item[(c)] Under the assumptions of Theorem~\ref{thm:sharp}, statement (b) holds for every $r>\vartheta\eps$, and for $N_n(\vartheta\eps)$.
\end{enumerate}
\end{theorem}

This theorem extends the result of Stubenrauch and collaborators~\cite[Appendix B]{Stubenrauch} where the authors find that fixed points accumulate on the shell defined by $q=\frac 2 3 \eps$ at leading order and for $S=\tanh$. Our estimates allow deriving an explicit expression for the profile of complexity, near the transition, across shells defined by values of $q$, for a more general class of functions $S$ that cover cases (i) and (ii) of Theorem~\ref{thm:shape}.

Theorems~\ref{thm:shape} and~\ref{thm:local-profile} are proved in Section~\ref{sec:sharp}, using Proposition~\ref{prop:sharpupper}, which is proved in Appendix~\ref{append:shape} together with the statement of Theorem~\ref{thm:shape} for $\sigma<1$. The proof also provides a methodology to handle the cases where $\Delta=0$, which include $s_2=s_3=0$, and that are not covered in the theorems. Those cases correspond to situations where the expansions used in the proof degenerate at the order we compute them, but higher-order expansions could classify further those situations. 

Contrasting with Theorem~\ref{thm:sharp}, Theorem~\ref{thm:shape} considers only fixed points in the vicinity of the origin, because without global assumptions on $S$, fixed points may arise away from the origin, and it is easy to construct such examples, for instance by gluing together $\tanh(x)$ near the origin with $\tanh(Lx)$ away from the origin with $L>1$. In detail, for $\rho>0$, we can find a family of smooth increasing sigmoids $S_{\rho,L}$, with derivatives bounded uniformly in $\rho$, such that $S_{\rho,L}(x)=\tanh(x)$ for $\vert x\vert \leq \rho$ and $S_{\rho,L}(x)=\tanh(Lx)$ for $\vert x\vert >2\rho$. With $S(x)=\tanh(Lx)$, the complexity is positive for $\sigma$ slightly above $L^{-1}<1$, so we can find $\rho$ small enough such that $\Sigma(\sigma)>0$ for $S_{\rho,L}$.

The classification of Theorem~\ref{thm:shape} is evocative of the bifurcations of the associated 
scalar equation $x=\sigma S(x)$ (see Figure~\ref{fig:Figure}(C)). 
For that system, the conditions $s_2=0$, $s_3<0$
(case (i)) are the non-degeneracy conditions of the supercritical pitchfork bifurcation, the condition $s_2\neq0$ (case (ii)) is the non-degeneracy condition of the transcritical bifurcation, and $s_2=0$, $s_3>0$ (a subcase of case (iii)) those of the subcritical pitchfork, but the condition on the sign of $\Delta$ when $s_2\neq0$ is specific to the problem at hand and has no analog in dimension one. The regularity assumptions are also essential and we do not expect the cubic law to arise in non-smooth systems, even when $S$ is odd (see discussion about a piecewise-linear case). 

Finally, because it is general and has potential applications beyond the case treated here, we include our result on determinants of some Gaussian random matrices. 

\begin{theorem}\label{thm:C}
Let $A,B\in\R^{n\times m}$ with $m\le n$ be deterministic matrices and $G\in\R^{n\times n}$ a Gaussian matrix with i.i.d.\ $\mathcal N(0,s^2)$ entries. We have:
\begin{equation}\label{eq:thmC-moment}
\E\big[\det\big((A+GB)^T(A+GB)\big)\big]=\sum_{k=0}^m s^{2k}\,\frac{(n-m+k)!}{(n-m)!}\;c_k
\end{equation}
where $c_0,\dots,c_m\ge0$ are the coefficients of the polynomial $\det(A^TA+tB^TB)=\sum_{k=0}^mc_kt^k$.

Moreover, {let $A\in\R^{n\times n}$ be a deterministic matrix and let $G\in\R^{n\times n}$} have i.i.d.\ $\mathcal N(0,\sigma^2/n)$ entries. Then, there exists some $n_0$ such that for $n\geq n_0$, we have
\begin{equation}\label{eq:thmC-selfavg}
\log\E[\det(A+G)^2]-Cn^{2/3}\ \le\ \log\det(A+G)^2\ \le\ \log\E[\det(A+G)^2]+\log n
\end{equation}
with probability at least $1-{4}/n$, for some constant $C$ depending on $\sigma$. Both $n_0$ and $C$ depend only on $\sigma$ and are independent of $A$.  

As a consequence, after possibly increasing $C$ and $n_0$, for all $n\ge n_0$ and all deterministic matrices $A,B\in\R^{n\times n}$,
\begin{equation}\label{eq:thmC-L1L2}
\tfrac12\,e^{-\frac{C}{2}n^{2/3}}\,\big(\E[\det(A+GB)^2]\big)^{1/2}\ \le\ \E\big[|\det(A+GB)|\big]\ \le\ \big(\E[\det(A+GB)^2]\big)^{1/2} .
\end{equation}
\end{theorem}

In addition to providing a formula for the determinant, this theorem proves a self-averaging property, in the sense that the logarithm of $\det(A+G)^2$ is equal to the logarithm of its expected value, up to an error of order $O(n^{2/3})$. For real symmetric Gaussian matrices with a mean and a variance profile, the exponential asymptotics of the expected absolute determinant were obtained in~\cite{BBM} in terms of the solution of a matrix Dyson equation; it is also shown there that $\E[\det^2]$ and $(\E|\det|)^2$ agree at the exponential scale, which is relevant to Theorem~\ref{thm:C}. Our theorem concerns non-symmetric matrices $A+GB$ and is uniform in $A$ and $B$, which is important because in the Kac--Rice formula we study, $A_0$ and $B=PD_x$ depend on $x$, and the entries $S'(x_i)$ of $D_x$ are not bounded away from zero, so no lower bound on the variance profile is available. The proof of the self-averaging property follows a method proposed by Tao and Vu~\cite{TV10}. This will imply that the determinant in the Kac--Rice formula $\E[|\det(A+GB)|]$ is equal to $\big(\E[\det(A+GB)^2]\big)^{1/2}e^{O(n^{2/3})}$ uniformly in $A$ and $B$, which will be expressed explicitly from the first statement of the Theorem. Theorem~\ref{thm:C} is proved in Appendix~\ref{sec:selfavg} independently of the rest of the derivations.

\section{Kac--Rice formula}\label{sec:KR}

In this section, we specify more explicitly each of the terms involved in the Kac--Rice formula~\eqref{eq:KacRiceIntro} recalled in the introduction 
and check that it applies in our setting with $f(x)=-x+JS(x)$. First, for fixed $x\neq 0$, $f(x)\sim\mathcal N(-x,\sigma^2q_n(x)I_n)$ with $q_n(x)>0$ by \textbf{(A)}, so the density $p_{f(x)}(0)$ that arises in the Kac--Rice formula is given by:
\begin{equation}\label{eq:dens}
p_x(0):=(2\pi\sigma^2q_n(x))^{-n/2}\exp\Big(-\frac{|x|^2}{2\sigma^2q_n(x)}\Big).
\end{equation}

The Kac--Rice formula also relies on the determinant of the Jacobian of $f$, in our case $-I+J D_x$, at the fixed points, that is, conditional on $f(x)=0$, that is, $x=JS(x)$. This conditioning can be expressed as a rank one perturbation of a Gaussian matrix, which enforces that $J$ sends $S(x)$ onto $x$. We formalize this conditioning in the following:

\begin{lemma}\label{lem:cond}
Fix $x\ne0$, let $\hat s=S(x)/|S(x)|$ and $P=I-\hat s\hat s^{T}$ the orthogonal projection on the complement of $\hat s$. Conditionally on $f(x)=0$, we have:
\[
J\ \overset{\mathcal L}{=}\ \frac{x\,S(x)^T}{|S(x)|^2}+\tilde JP,
\]
where $\tilde J$ has i.i.d.\ $\mathcal N(0,\sigma^2/n)$ entries. 
\end{lemma}
An important consequence of this Lemma is that $J_f(x)=-I+JD_x\ \overset{\mathcal L}{=}\ A_0+\tilde JB$ with
$A_0=-I+xv^T$, $v=\frac{D_xS(x)}{|S(x)|^2}$ and $B=PD_x$, which motivates the form of matrices considered in Theorem~\ref{thm:C}. 

\begin{proof}
As observed before the statement, the conditioning prescribes the image of $\hat{s}$ through $J$. We can thus take this into account by splitting $J$ into its action on the span of $\hat{s}$ and its orthogonal hyperplane, $J=J\hat s\hat s^T+JP$, and the conditioning implies that $J\hat s\hat s^T = x\hat{s}^T/|S(x)|$. It thus remains to show that the conditioning does not affect the law of $JP$, that is, $JP\overset{\mathcal L}{=} \tilde{J}P$, which is valid because $P$ is an orthogonal projection on the hyperplane orthogonal to $\hat{s}$, hence $J\hat s$ and $JP$ are independent, and the condition only acts on the projection on $\hat{s}$. The conditioning is thus that of $\tilde JP$ with $\tilde J$ an unconditioned matrix with i.i.d.\ $\mathcal N(0,\sigma^2/n)$ entries.
\end{proof}

We now state and prove the application of Kac--Rice in our setting:

\begin{proposition}\label{prop:KR}
Under assumptions \textbf{(A)} and with the {notations} of Lemma~\ref{lem:cond}, for every Borel set $\mathcal B\subset\R^n\setminus\{0\}$,
\[
\E\big[\#\{x\in\mathcal B:\ f(x)=0\}\big]=\int_{\mathcal B} p_x(0)\ \E\big[\,|\det(A_0+\tilde JB)|\,\big]\,dx .
\]
\end{proposition}
\begin{proof}
We check that the problem at hand satisfies all four conditions of~\cite[Theorem~6.2]{AW} on the open $U=\R^n\setminus\{0\}$:
\renewcommand{\theenumi}{(\roman{enumi})}
\begin{enumerate}
\item $f(x)$ is Gaussian, since it is affine in $J$; 
\item $x\mapsto f(x)$ is \ $C^1$ under our standing assumptions; 
\item $f(x)$ is non-degenerate on $U$, since $\mathrm{Var}(f(x))=\sigma^2q_n(x)I\succ 0$ under the assumption that $S(x)\neq 0$ for $x\neq 0$. 
\item $\mathbb P\{\exists x\in U:\ f(x)=0,\ \det J_f(x)=0\}=0$. To prove this, {Aza\"is and Wschebor}~\cite[Proposition~6.5]{AW} show that a sufficient 
condition is that $f$ is $C^2$ (which is valid under our assumptions) and that the density of $f(x)$ is bounded, uniformly for $x$ in a compact set and for values in a neighborhood of $0$. Here, the density is bounded everywhere, except at the origin. It is in particular uniformly bounded on the compact sets $K_j=\{1/j\le|x|\le j\}$ (by $(2\pi\sigma^2\min_{K_j}q_n)^{-n/2}<\infty$),
so we have $\mathbb P\{\exists x\in K_j:\ f(x)=0,\ \det J_f(x)=0\}=0$, which extends to $U=\bigcup_jK_j$ by countable union. 
\end{enumerate}
Theorem~6.2 of~\cite{AW} then gives the formula for every Borel $\mathcal B\subset U$, with
$\E[|\det J_f(x)|\,|\,f(x)=0]$, which is $\E[|\det(A_0+\tilde JB)|]$ by Lemma~\ref{lem:cond}.
\end{proof}

The rest of the paper consists in estimating this integral through a variational approach outlined in the previous section. Our first step is to bound the expected determinant of the Jacobian that appears in the Kac--Rice formula with an exponential term with a rate depending on the map $\Phi$ defined in equation~\eqref{eq:Phi}. 

\begin{proposition}\label{prop:UpperLowerdet}
Under assumptions \textbf{(A)}, for $A_0$, $B$ and $v$ defined after Lemma~\ref{lem:cond} and $\tilde{J}$ an $n\times n$ matrix with i.i.d.\ $\mathcal N(0,\sigma^2/n)$ entries, we have:
\[
\rho(x)^2e^{-Cn^{2/3}}e^{n\,\Phi(\hat{\mu}_n^x)}\leq \E[|\det(A_0+\tilde JB)|]\ \le\ \sqrt{3n}\,\Big(1+\frac{L|x|}{|S(x)|}\Big)^2e^{n\,\Phi(\hat{\mu}_n^x)},
\]
for all $n\geq n_0$ and all $x\neq0$, with $C$ and $n_0$ depending on $\sigma$ and $L$, and $\rho(x)=\min\Big\{1,\ \frac{|1-v\cdot x|}{1+|x||v|}\Big\}$. 
 
\end{proposition}
\begin{proof}
By Theorem~\ref{thm:C}, there are $C$ and $n_0$ such that 
\[
\tfrac12\,e^{-\frac{C}{2}n^{2/3}}\,\E[\det(M)^2]^{1/2}\ \le\ \E[|\det M|]\ \le\ \E[\det(M)^2]^{1/2},
\]
where  $M=A_0+\tilde JB$, so the proposition reduces to estimating $\E[\det M ^2]$, for which we show:
\begin{equation}\label{eq:sandwich}
c\,\rho(x)^4\,e^{2n\Phi(\hat\mu_n^x)}\ \le\ \E[\det(M)^2]\ \le\ 3n\,(1+|x||v|)^4\,e^{2n\Phi(\hat\mu_n^x)} .
\end{equation}
for $c>0$, depending only on $\sigma$ and $L$. Once this is proven, the upper bound of the proposition is proven since $|v|\le L/|S(x)|$, and the lower bound is proven noting that, by~\eqref{eq:sandwich}, $\E[|\det M|]\ge\frac12\sqrt c\,\rho^2e^{n\Phi-Cn^{2/3}/2}$ for $n\ge n_0$ (the constant $\frac12\sqrt c$ can be absorbed in the exponent by increasing $C$ and $n_0$, which then depend on $\sigma$ and $L$).

We now prove~\eqref{eq:sandwich}. By application of Theorem~\ref{thm:C}, we get that $\E[\det(M)^2]=\sum_{k=0}^nk!\,\left(\frac{\sigma}{\sqrt{n}}\right)^{2k}c_k$, where $\sum_kc_kt^k=\det(A_0^TA_0+t D_xPD_x )$, and using $k!=\int_0^\infty u^ke^{-u}\,du$, %
\begin{equation}\label{eq:laplace}
\E[\det(M)^2]=\frac n{\sigma^2}\int_0^\infty e^{-nt/\sigma^2}\det\big(A_0^TA_0+tD_xPD_x\big)\,dt .
\end{equation}

We now compare the determinant in the integrand with $\pi(t)=\prod_{i=1}^n(1+tD_{ii}^2)$, where $D_{ii}$ is the $i$-th diagonal coefficient of $D_x$, and show that for every $t\ge0$,
\begin{equation}\label{eq:factor}
\frac{\rho^4}{1+tL^2}\,\pi(t)\ \le\ \det\big(A_0^TA_0+t D_xPD_x\big)\ \le\ (1+|x||v|)^4\,\pi(t) .
\end{equation}
We first replace $A_0^TA_0$ by the identity. The matrix $R:=D_xPD_x=D_x^2-(D_x\hat s)(D_x\hat s)^T$ is a rank-one perturbation of $D_x^2$, so the matrix determinant lemma~\cite{HJ} gives $\det(I+tR)=\pi(t)\sum_i\hat s_i^2/(1+tD_{ii}^2)$. Since $\sum_i\hat s_i^2=1$ and $|D_{ii}|\le L$, this yields
\[
\frac{\pi(t)}{1+tL^2}\ \le\ \det(I+tR)\ \le\ \pi(t) .
\]
It remains to show that the ratio $\det(A_0^TA_0+tR)/\det(I+tR)$ lies between $\rho^4$ and $(1+|x||v|)^4$. The matrix $A_0^TA_0-I=-vx^T-xv^T+|x|^2vv^T$ has rank at most two, so all eigenvalues of $A_0^TA_0$ are equal to one, except possibly two of them. These two are at most $\|A_0\|^2\le(1+|x||v|)^2$ and their product is $\det(A_0)^2=(1-v\cdot x)^2$, so both lie between $\rho^2$ and $(1+|x||v|)^2$. Since $\rho\le1$ and $R\succeq0$, we deduce
\[
\rho^2\,(I+tR)\ \preceq\ A_0^TA_0+tR\ \preceq\ (1+|x||v|)^2\,(I+tR) .
\]
The eigenvalues of $(I+tR)^{-1/2}(A_0^TA_0+tR)(I+tR)^{-1/2}$ therefore lie between $\rho^2$ and $(1+|x||v|)^2$, and all its eigenvalues are equal to one except possibly two of them, so its determinant lies between $\rho^4$ and $(1+|x||v|)^4$, and~\eqref{eq:factor} follows.

We next bound the integral. Combining~\eqref{eq:laplace} and~\eqref{eq:factor},
\[
\frac{n\rho^4}{\sigma^2}\int_0^\infty\frac{e^{-nt/\sigma^2}\pi(t)}{1+tL^2}\,dt\ \le\ \E[\det(M)^2]\ \le\ \frac{n(1+|x||v|)^4}{\sigma^2}\int_0^\infty e^{-nt/\sigma^2}\pi(t)\,dt .
\]
By~\eqref{eq:Phi} the maximum of $e^{-nt/\sigma^2}\pi(t)$ over $[0,\sigma^2]$ is $e^{2n\Phi}$. For the upper bound, the integrand is at most $e^{2n\Phi}$ on $[0,\sigma^2]$, and for $t\ge\sigma^2$, writing $y=t/\sigma^2 \geq 1$, we have $\pi(t)\le y^n\pi(\sigma^2)$, hence $e^{-nt/\sigma^2}\pi(t)\le(ye^{1-y})^ne^{2n\Phi}\le ye^{1-y}e^{2n\Phi}$. Since $\int_1^\infty ye^{1-y}dy=2$, the integral on the right is at most $3\sigma^2e^{2n\Phi}$. For the lower bound, we integrate near $t^*\in[0,\sigma^2]$ where the maximum is reached. For $t\in[t^*,t^*+\frac1n]$, since $\pi$ is nondecreasing, $e^{-nt/\sigma^2}\pi(t)\ge e^{2n\Phi-1/\sigma^2}$, and $1+tL^2\le1+(1+\sigma^2)L^2$. The integral on the left is thus at least $\frac1n\,e^{2n\Phi-1/\sigma^2}/(1+(1+\sigma^2)L^2)$, which gives~\eqref{eq:sandwich} with $c=e^{-1/\sigma^2}/\big(\sigma^2(1+(1+\sigma^2)L^2)\big)$.
\end{proof}

\section{Variational formulation of the complexity}\label{sec:A}

As explained in the introduction and formalized in Theorem~\ref{thm:A}, the growth rate of $\E[N_n(\delta)]$ is the supremum $\Sigma_\delta(\sigma)$ of the function $F(\nu,\tau)$ over $\tau$ and over the densities $\nu$ with $q(\nu)\ge\delta$. We estimate the supremum over the densities with $q(\nu)=q$ fixed through the Lagrangian function
\begin{equation}\label{eq:Lagrangian}
\begin{aligned}
\mathcal L_{q,\tau}(\nu,\lambda)={}&H(\nu)+\int\Big(\frac12\log\big(1+\tau S'^2\big)-\frac{y^2}{2\sigma^2q}\Big)d\nu-\lambda\Big(\int S^2d\nu-q\Big)\\
&-\frac12\log(2\pi\sigma^2q)-\frac\tau{2\sigma^2},
\end{aligned}
\end{equation}
where $\lambda\in\R$ is the Lagrange multiplier of the constraint (so $\mathcal L_{q,\tau}(\nu,\lambda)=F(\nu,\tau)$ when $q(\nu)=q$). The advantage of the Lagrangian is that its supremum over all densities $\nu$ (without constraint) is explicit. That maximum is the \emph{dual function} $\Psi(q,\tau,\lambda)$ defined as:
\begin{equation}\label{eq:Psi}
\Psi(q,\tau,\lambda)=\log\E\Big[\sqrt{1+\tau S'(\sigma\sqrt q Z)^2}\;e^{-\lambda\,(S(\sigma\sqrt qZ)^2-q)}\Big]-\frac{\tau}{2\sigma^2}{,}
\end{equation}
for $q>0$, $\tau\ge0$, $\lambda\in\R$ and $Z\sim\mathcal N(0,1)$, which is finite and continuous\footnote{ Using that $S$ and $S'$ are bounded and continuous, by dominated convergence.}.

In this section, we show that $F(\nu,\tau)\le\Psi(q(\nu),\tau,\lambda)$ for every $\lambda$ (Lemma~\ref{lem:dual}), and that the infimum of $\Psi$ over $\lambda$ is equal to the maximum of $F(\cdot,\tau)$ under the constraint $q(\nu)=q$ (Proposition~\ref{prop:dualeq}), which allows us to show that $\Sigma_\delta(\sigma)$ is the growth rate of $\E[N_n(\delta)]$.

\begin{lemma}\label{lem:dual}
Let $q>0$, $\tau\ge0$ and $\lambda\in\R$. For every probability density $\nu$ with finite second moment and $q(\nu)=q$, we have $F(\nu,\tau)\le\Psi(q,\tau,\lambda)$.
\end{lemma}

\begin{proof}
This result is a direct consequence of the Donsker--Varadhan inequality stating that, for every function $\psi$ with $\int e^\psi<\infty$, $H(\nu)+\int\psi\,d\nu\le\log\int e^{\psi}$, with equality if and only if $\nu\propto e^\psi$. 

By definition~\eqref{eq:F} and Donsker--Varadhan's inequality, for $\nu$ with $q(\nu)=q$, we have:
\[F(\nu,\tau)=H(\nu)+\int\psi_\lambda\,d\nu-\frac12\log(2\pi\sigma^2q)-\frac\tau{2\sigma^2}\leq \log \int e^{\psi_\lambda}-\frac12\log(2\pi\sigma^2q)-\frac\tau{2\sigma^2}\] 
with $\psi_\lambda(y)=-\frac{y^2}{2\sigma^2q}+\frac12\log(1+\tau S'(y)^2)-\lambda(S(y)^2-q)$. We thus have:
\begin{align*}
F(\nu,\tau) & \leq \log \int \sqrt{1+\tau S'(y)^2} e^{-\lambda(S(y)^2-q)} e^{-\frac{y^2}{2\sigma^2q}}dy-\frac12\log(2\pi\sigma^2q)-\frac\tau{2\sigma^2}\\
&= \log \Big(\sqrt{2\pi\sigma^2q}\;\E\big[\sqrt{1+\tau S'(\sigma\sqrt qZ)^2}\,e^{-\lambda(S(\sigma\sqrt qZ)^2-q)}\big]\Big)-\frac12\log(2\pi\sigma^2q)-\frac\tau{2\sigma^2}\\
& =\Psi(q,\tau,\lambda).
\end{align*}
\end{proof}

\begin{proposition}\label{prop:dualeq}
Assume \textbf{(A)}, let $\tau\ge0$ and $\bar s=\sup_yS(y)^2$.
\begin{enumerate}
\item[(a)] If $0<q<\bar s$, the function $\lambda\mapsto\Psi(q,\tau,\lambda)$ is strictly convex and reaches its minimum at a unique point $\lambda^*$. The density
\[
\nu^*(y)\ \propto\ \sqrt{1+\tau S'(y)^2}\,\exp\Big(-\frac{y^2}{2\sigma^2q}-\lambda^*S(y)^2\Big)
\]
satisfies $q(\nu^*)=q$, and it maximizes $F(\cdot,\tau)$ among the densities with $q(\nu)=q$:
\[
\sup\{F(\nu,\tau):\ q(\nu)=q\}\ =\ F(\nu^*,\tau)\ =\ \inf_{\lambda\in\R}\Psi(q,\tau,\lambda) .
\]
\item[(b)] If $q\ge\bar s$, no density satisfies $q(\nu)=q$, and $\inf_\lambda\Psi(q,\tau,\lambda)=-\infty$.
\end{enumerate}
Consequently,
\begin{equation}\label{eq:D}
\Sigma_\delta(\sigma)=\sup_{q\ge\delta,\ 0\le\tau\le\sigma^2}\ \inf_{\lambda\in\R}\ \Psi(q,\tau,\lambda).
\end{equation}
\end{proposition}

\begin{proof}
Fix $q>0$ and $\tau\ge0$. To show that $\Psi$ is convex, we differentiate~\eqref{eq:Psi} in $\lambda$, and since $S$ and $S'$ are bounded, we can swap the derivative and the expectation and get:
\[
\partial_\lambda\Psi(q,\tau,\lambda)=q-\int S^2d\nu_\lambda,\quad\text{where}\quad\nu_\lambda(y)\ \propto\ \sqrt{1+\tau S'(y)^2}\,\exp\Big(-\frac{y^2}{2\sigma^2q}-\lambda S(y)^2\Big).
\]
Differentiating once more, since $\partial_\lambda\nu_\lambda=\big(\int S^2d\nu_\lambda-S^2\big)\nu_\lambda$, we get
\[
\partial^2_\lambda\Psi(q,\tau,\lambda)=\int S^4d\nu_\lambda-\Big(\int S^2d\nu_\lambda\Big)^2 ,
\]
which is the variance of $S^2$ under $\nu_\lambda$. It is strictly positive, because $\nu_\lambda$ is strictly positive on $\R$ and $S^2$ is not constant, so $\Psi$ is strictly convex in $\lambda$. 

We next identify the limits of $\partial_\lambda\Psi$. Since $\nu_\lambda$ is proportional to $\nu_0\,e^{-\lambda S^2}$, for every $\eta>0$ and $\lambda>0$ we have $\nu_\lambda(\{S^2\ge\eta\})\le e^{-\lambda\eta/2}/\nu_0(\{S^2<\eta/2\})$, which tends to $0$ as $\lambda\to+\infty$, so $\int S^2d\nu_\lambda\to0$. In the same way, $\nu_\lambda(\{S^2\le\bar s-\eta\})\to0$ as $\lambda\to-\infty$, and $\int S^2d\nu_\lambda\to\bar s$. Therefore $\partial_\lambda\Psi$ increases from $q-\bar s$ to $q$.

(a) For $0<q<\bar s$, $\partial_\lambda \Psi$ goes from $q-\bar s<0$ to $q>0$, so it vanishes at a unique $\lambda^*$ and $\lambda\mapsto\Psi(q,\tau,\lambda)$ reaches its unique minimum there. The condition $\partial_\lambda \Psi=0$ implies that $q(\nu_{\lambda^*})=q$. Moreover, $\nu_{\lambda^*}$ (which is $\nu^*$ in the proposition) is proportional to $e^{\psi_{\lambda^*}}$ where $\psi_{\lambda}$ is defined in the proof of Lemma~\ref{lem:dual}, so the Donsker--Varadhan inequality is an equality for $\nu=\nu_{\lambda^*}$ and $\lambda=\lambda^*$, hence $F(\nu,\tau)\leq \Psi(q,\tau,\lambda^*)=F(\nu_{\lambda^*},\tau)$ for every $\nu$ with $q(\nu)=q$. 

(b) For $q>\bar s$, $S^2-q$ is uniformly negative (and for $q=\bar s$, $S^2<\bar s$ a.e. and $\int S^2 d\nu -q<0$) so by dominated convergence $\Psi(q,\tau,\lambda)\to-\infty$ when $\lambda \to -\infty$. 

We now prove~\eqref{eq:D}. Since $F(\nu,\tau)$ is decreasing in $\tau$ for $\tau>\sigma^2$, the maximum over $\tau\ge0$ in~\eqref{eq:F} is attained in $[0,\sigma^2]$, so
\[
\Sigma_\delta(\sigma)=\sup_{0\le\tau\le\sigma^2}\ \sup_{q\ge\delta}\ \sup\{F(\nu,\tau):\ q(\nu)=q\}=\sup_{0\le\tau\le\sigma^2}\ \sup_{q\ge\delta}\ \inf_{\lambda\in\R}\Psi(q,\tau,\lambda),
\]
using (a) for $q<\bar s$ while by (b) the values $q\ge\bar s$ do not contribute when taking the supremum.
\end{proof}

\begin{remark}
As noted, this method is parallel to the saddle-point argument in statistical physics, and the maximizers have the three-parameter form $\sqrt{1+\alpha S'^2}\exp(-(y^2+\gamma S^2)/{(}2\beta))$ that coincides exactly with those found in~\cite{Stubenrauch} with $\alpha=\tau$,
$\beta=\sigma^2q$ and $\gamma=2\beta\lambda^*$. 
\end{remark}

The missing link to prove Theorem~\ref{thm:A} is then to express the complexity in terms of the dual function, which is the topic of the next Proposition. Since it will be used to also prove Theorem~\ref{thm:local-profile}, we state it for $N_n(\delta,r)$ (note that $N_n(\delta,r)=N_n(\delta)$ for $r\ge\bar s$). 

\begin{proposition}\label{prop:window}\label{thm:upper}\label{thm:condlower}
Under assumption \textbf{(A)} and for $\sigma>0$, we have for each $\delta\in(0,\bar s)$ and $r\in(\delta,\infty]$: 
\begin{equation}\label{eq:local-bounds}
\lim_{n\to\infty}\frac1n\log\E[N_n(\delta,r)]\ =\ \sup_{\delta\le q\le r,\ 0\le\tau\le\sigma^2}\ \inf_{\lambda\in\R}\Psi(q,\tau,\lambda).
\end{equation}
\end{proposition}

While we have all ingredients to prove this property, the proof of this proposition is slightly more involved. It relies on proving an upper bound (Appendix~\ref{append:UpperBoud}) and a lower bound (Appendix~\ref{Appendix:CondLower}) on the Kac--Rice formula. Once this proposition is established, Theorem~\ref{thm:A} readily follows. 

\begin{proof}[Proof of Theorem~\ref{thm:A}]
Let $\delta\in(0,\bar s)$. By Proposition~\ref{prop:window}, the limit of $\frac1n\log\E[N_n(\delta)]$ exists and is equal to the supremum of $\inf_\lambda\Psi(q,\tau,\lambda)$ over $q\ge\delta$ and $0\le\tau\le\sigma^2$, which is $\Sigma_\delta(\sigma)$ by the duality formula~\eqref{eq:D}, and the form of the maximizers is also covered in Proposition~\ref{prop:dualeq}(a).
\end{proof}

\section{Estimates of complexity bounds and asymptotic behavior}\label{sec:B}

Building upon the Kac--Rice formula and the dual representation of the complexity~\eqref{eq:D}, we now prove the closed-form estimates claimed in the main results: the global bound of Corollary~\ref{cor:kappa}, and the complexity equivalent near the transition of Theorem~\ref{thm:sharp} and Theorem~\ref{thm:shape} as well as the distribution of fixed points of Theorem~\ref{thm:local-profile}. This section relies on the estimates that are stated and proven in Appendix~\ref{append:shape}.

\subsection{Proof of Corollary~\ref{cor:kappa}}\label{Append:ProofCor}

By the dual formula~\eqref{eq:D}, it suffices to bound $\Psi(q,\tau,\lambda)$, uniformly in $q>0$ and $\tau\in[0,\sigma^2]$, for one value of $\lambda$. We take $\lambda=-\theta/q$ with $0\le\theta<\frac1{2\sigma^2}$, for which the definition~\eqref{eq:Psi} reads
\[
\Psi\big(q,\tau,-\tfrac\theta q\big)=\log\E\Big[\sqrt{1+\tau S'(Y)^2}\;e^{\theta\,(S(Y)^2/q-1)}\Big]-\frac\tau{2\sigma^2},\qquad Y=\sigma\sqrt q\,Z .
\]
Under \textbf{(A$'$)} we have $|S'|\le1$ and $S(Y)^2\le Y^2=\sigma^2qZ^2$, hence
\[
\Psi\big(q,\tau,-\tfrac\theta q\big)\ \le\ \underbrace{\tfrac12\log(1+\tau)-\frac{\tau}{2\sigma^2}}_{R(\tau)}\ +\ \underbrace{\log\E\big[e^{\theta(\sigma^2Z^2-1)}\big]}_{Q(\theta)\,=\,-\theta-\frac12\log(1-2\theta\sigma^2)} .
\]
The function $R$ is concave and maximal over $[0,\sigma^2]$ at $\tau=(\sigma^2-1)_+$, where it is equal to $\kappa(\sigma)$ if $\sigma\ge1$ and to $0$ if $\sigma\le1$. The function $Q$ is convex, and minimal over $\theta\ge0$ at $\theta=(1-\sigma^2)_+/(2\sigma^2)$, where it is equal to $0$ if $\sigma\ge1$ and to $-\kappa(\sigma)$ if $\sigma\le1$, and using Proposition~\ref{prop:window} ends the proof. %

\subsection{Complexity near the transition}\label{sec:sharp}

We finally refine the description of the complexity and fixed point locations at the transition, for $\sigma=1+\eps$ with $\eps$ small. To find a lower bound of the complexity, we will estimate $F$ at a Gaussian density (Proposition~\ref{thm:lower}), and for the upper bound, we use the value of $\Psi$ at a suitable multiplier $\lambda$ in the dual formula~\eqref{eq:D} (Proposition~\ref{prop:sharpupper}).

We write $S(y)=y+s_2y^2+s_3y^3+O(y^4)$ near $0$, and set
\begin{equation}\label{eq:aeff}
a_\rho=-(\tfrac12s_2^2+s_3),\qquad a_{\det}=-(\tfrac23s_2^2+s_3),\quad\text{so that}\quad a_\rho-a_{\det}=\frac{s_2^2}6,\quad a_\rho+a_{\det}=\frac\Delta6 .
\end{equation}
The two cases of Theorem~\ref{thm:shape} in which the complexity is estimated are described by an exponent $k$ and a profile $p$:
\begin{equation}\label{eq:cases}
\begin{aligned}
&\text{(i)}\ s_2=0,\,s_3<0: &&\! k=3, &&\! p(b)=12a^2b^2(1-3ab), &&\! b_c=\tfrac1{3a}, &&\! b_m=\tfrac2{9a}, &&\! p(b_m)=\big(\tfrac23\big)^4;\\
&\text{(ii)}\ s_2\ne0,\,\Delta>0: &&\! k=2, &&\! p(b)=s_2^2b\big(1-\tfrac\Delta4b\big), &&\! b_c=\tfrac4\Delta, &&\! b_m=\tfrac2\Delta, &&\! p(b_m)=\tfrac{s_2^2}\Delta ,
\end{aligned}
\end{equation}
where $a=-s_3$ in case (i). In both cases, $(b_c,b_m)$ are defined such that $p$ is positive on $(0,b_c)$, negative on $(b_c,\infty)$, and maximal at $b_m$. 

\begin{proposition}[Gaussian trial densities]\label{thm:lower}
Assume \textbf{(A)}, $S\in C^8$ near $0$, and that we are in case (i) or (ii) of~\eqref{eq:cases}. For $V\in(0,b_c)$, let $\nu_V$ be the centered Gaussian density of variance $\eps V$ and $T_V=2(1-3a_{\det}V)$. Then $T_V>0$ and, for $\sigma=1+\eps$ and as $\eps\downarrow0$, uniformly for $V$ in compact subsets of $(0,b_c)$,
\[
F(\nu_V,\eps T_V)=\eps^k\,p(V)+O(\eps^{k+1})\qquad\text{and}\qquad q(\nu_V)=\eps V+O(\eps^2) .
\]
In particular, $\Sigma(1+\eps)\ge\eps^kp(b_m)-C\eps^{k+1}$.
\end{proposition}

\begin{proof}
For $\nu$ a centered Gaussian density, the functional $F$ defined by~\eqref{eq:F} reduces to:
\begin{equation}\label{eq:F_in_Appendix}
F(\nu,\tau)=\tfrac12\big(1+\log\varrho-\varrho\big)+\frac12\int\log(1+\tau S'^2)\,d\nu-\frac\tau{2\sigma^2},\qquad\varrho=\frac{m_2(\nu)}{\sigma^2q(\nu)}
\end{equation}
where we used  $H(\nu)=\frac12\log(2\pi e\,m_2(\nu))$. Moreover, for $\nu=\nu_V$, $\tau=\eps T$ and $\sigma=1+\eps$,
\[
q(\nu_V)=\eps V\,(1-6a_\rho\,\eps V)+O(\eps^3),\qquad\int S'^2d\nu_V=1-6a_{\det}\,\eps V+O(\eps^2)
\]
since $S(y)^2=y^2+2s_2y^3+(s_2^2+2s_3)y^4+O(y^5)$ and the odd moments of $\nu_V$ vanish. These expressions combine to yield $\varrho=1-2\eps(1-3a_\rho V)+O(\eps^2)$. We can now estimate $F$ according to its formula~\eqref{eq:F_in_Appendix}. The first term is $-\frac14(\varrho-1)^2+O(\eps^3)=-\eps^2(1-3a_\rho V)^2+O(\eps^3)$. The last two terms are $\eps^2\big[T(1-3a_{\det}V)-\frac{T^2}4\big]+O(\eps^3)$. Altogether, and completing the square, we get:
\begin{align}\label{eq:F2}
\nonumber F(\nu_V,\eps T) &= -\eps^2(1-3a_\rho V)^2 + \eps^2\big[T(1-3a_{\det}V)-\frac{T^2}4\big]+O(\eps^3)\\
&=\eps^2\Big[-\tfrac14\big(T-T_V\big)^2+(1-3a_{\det}V)^2-(1-3a_\rho V)^2\Big]+O(\eps^3).
\end{align}
This expression is maximal at $T=T_V$, where the bracket is equal to $3V(a_\rho-a_{\det})\big(2-3V(a_\rho+a_{\det})\big)=p(V)$ in case (ii) by~\eqref{eq:aeff}. In case (i), since $a_{\det }=a_\rho$, the expression vanishes, and we expand at order 3 to get:
\begin{equation}\label{eq:F3}
F(\nu_V,\eps T_V)=12\,a^2V^2(1-3aV)\,\eps^3+O(\eps^4)=\eps^3p(V)+O(\eps^4).
\end{equation}
Furthermore, the remainders are uniform for $V$ and $T$ in compact sets. Indeed, since $S\in C^8$ near $0$ and $S$, $S'$ are bounded, the Taylor expansions of $S^2$ and of the powers of $S'^2$ hold on all of $\R$ with remainders bounded by $Cy^8$ and $Cy^6$, and $\log(1+\eps TS'^2)$ is equal to its Taylor polynomial of order three in $\eps TS'^2$ up to a uniform error $O(\eps^4)$.

Finally, it is easy to check that $T_V$ is positive for $V<b_c$, in case (i), since $3aV<1$, and in case (ii) since $3a_{\det}b_c=2a_{\det}/(a_\rho+a_{\det})<1$. The final statement is simply using $\Sigma(\sigma)\ge F(\nu_{b_m},\eps T_{b_m})$.
\end{proof}

We now establish the upper bounds necessary to prove our theorems. For convenience, we write below $g(q,\tau)=\inf_{\lambda\in\R}\Psi(q,\tau,\lambda)$, so that, by~\eqref{eq:D}, $\Sigma_\delta(\sigma)=\sup_{q\ge \delta,0\leq \tau\le\sigma^2} g(q,\tau)$.

\begin{proposition}[Upper bound at the transition]\label{prop:sharpupper}\label{lem:profile3}\label{lem:profile2}
Assume \textbf{(A)}, $S\in C^8$ near $0$, and that we are in case (i) or (ii) of~\eqref{eq:cases}. For every $K>b_c$, there are $\beta_0>0$, $\eps_0>0$, $c>0$ and $C<\infty$, depending only on $S$ and $K$, such that for all $0<\eps\le\eps_0$, {all $\tau\in[0,\sigma^2]$ and all $q>0$ with $\sigma^2q\le\beta_0$, with $b=\sigma^2q/\eps$,}
\begin{equation}\label{eq:local-profile-upper}
g(q,\tau)\ \le\ \begin{cases}\max\big\{\eps^kp(b)+C\eps^{k+1},\ -c\,\eps^2\big\}&\text{if }b\le K,\\[1mm] -c\,\eps^2&\text{if }b\ge K.\end{cases}
\end{equation}
If assumption \textbf{(A$'$)} holds as well and $s_3<0$, then~\eqref{eq:local-profile-upper} holds for all $q>0$, and in particular $\Sigma(1+\eps)\le\big(\tfrac23\big)^4\eps^3+C\eps^4$.
\end{proposition}

The proof is given in Appendix~\ref{Append:Shap}. Combined with Propositions~\ref{prop:window} and~\ref{thm:lower}, it implies Theorems~\ref{thm:sharp}, \ref{thm:shape} and~\ref{thm:local-profile}, as we now show. 

\begin{proof}[Proof of Theorem~\ref{thm:sharp}]
{Under assumption \textbf{(A$'$)} we have $s_2=0$ and $s_3=-a<0$, so we are in case (i).} Let $0<\delta<\eps/(9a)$. Since $\Sigma_\delta\le\Sigma$, Proposition~\ref{prop:sharpupper} gives $\Sigma_\delta(1+\eps)\le(\frac23)^4\eps^3+C\eps^4$. For the lower bound, we apply Proposition~\ref{thm:lower} with $V=b_m=2/(9a)$. The density $\nu_{b_m}$ is admissible in the definition~\eqref{eq:Sigma} of $\Sigma_\delta$, since it satisfies $q(\nu_{b_m})=\eps b_m(1+O(\eps))$, which is larger than $\delta$ for $\eps$ small enough, because $\delta<\eps/(9a)=\eps b_m/2$. We thus have $\Sigma_\delta(1+\eps)\ge F(\nu_{b_m},\eps T_{b_m})\ge\big(\tfrac23\big)^4\eps^3-C\eps^4$.
\end{proof}

\begin{proof}[Proof of Theorem~\ref{thm:shape}, cases (i) and (ii)]
By Proposition~\ref{prop:window}, for $0<\delta<r<\bar s$,
\[
\lim_{n\to\infty}\frac1n\log\E[N_n(\delta,r)]=\sup_{\delta\le q\le r,\ 0\le\tau\le\sigma^2}g(q,\tau),
\]
so it suffices to show that this supremum is $\eps^kp(b_m)+O(\eps^{k+1})$. 

For the upper bound, fix $K>b_c$, let $\beta_0$ and $\eps_0$ be given by Proposition~\ref{prop:sharpupper}, and let $r_0\in(0,\bar s)$ be such that $(1+\eps_0)^2r_0\le\beta_0$. For $r\le r_0$, every $q\le r$ satisfies $\sigma^2q\le\beta_0$, so~\eqref{eq:local-profile-upper} applies. Since $0<p\le p(b_m)$ wherever $p$ is positive, it gives $g(q,\tau)\le\eps^kp(b_m)+C\eps^{k+1}$.

For the lower bound, it suffices to find one point of the domain at which $g$ is at least $\eps^kp(b_m)-C\eps^{k+1}$, and here again $\nu_{b_m}$ gives a good candidate. We take $q=q(\nu_{b_m})$ and $\tau=\eps T_{b_m}$. The condition on $\delta$ in the theorem is $\delta<\eps b_m/2$ in both cases, so $q=\eps b_m+O(\eps^2)$ belongs to $(\delta,r)$ for $\eps$ small enough, depending on $r$. Lemma~\ref{lem:dual} and Proposition~\ref{thm:lower} then give $g(q,\tau)\ge F(\nu_{b_m},\tau)\ge\eps^kp(b_m)-C\eps^{k+1}$.
\end{proof}

\begin{proof}[Proof of Theorem~\ref{thm:shape}(iii)]
Assume $\Delta<0$. By continuity of $F$ in $\sigma$, it suffices to show that, at $\sigma=1$, there are a density $\nu$ and $\tau\ge0$ such that $F(\nu,\tau)>0$. 
For a centered Gaussian $\nu$ with variance $w$ and $\tau=tw$ with $t\ge0$, formula~\eqref{eq:F_in_Appendix} at $\sigma=1$ and its expansion in Proposition~\ref{thm:lower} yield:
\begin{equation}\label{eq:F-critical}
F(\nu,tw)=w^2\Big[-\tfrac14\big(t+6a_{\det}\big)^2+9\big(a_{\det}^2-a_\rho^2\big)\Big]+O(w^3).
\end{equation}
If $s_2\neq0$, then $a_\rho>a_{\det}$ and $a_\rho+a_{\det}<0$ by~\eqref{eq:aeff}, hence $a_{\det}<0$ and $9(a_{\det}^2-a_\rho^2)=-s_2^2\Delta/4>0$, so with $t=-6a_{\det}>0$, the bracket is positive. If $s_2=0$, then $s_3>0$ and $a_\rho=a_{\det}=-s_3$, the quadratic term vanishes at $t=6s_3$, and at the next order, we get $F(\nu,6s_3w)=36\,s_3^3\,w^3+O(w^4)$, so in both cases $F(\nu,tw)>0$ for $w$ small enough.
\end{proof}

Finally, the statements of Theorem~\ref{thm:shape} pertaining to $\sigma<1$ use a different set of arguments, which are presented, together with that part of the proof, in Appendix~\ref{Append:Shap}. 

\begin{proof}[Proof of Theorem~\ref{thm:local-profile}]
By Proposition~\ref{prop:window}, each limit in the theorem is the supremum of $g(q,\tau)$ over $\tau\in[0,\sigma^2]$ and over $q$ in the corresponding window.

To prove (a), we show that the supremum of $g(q,\tau)$ over $q\in[b_1\eps,b_2\eps]$ is $\eps^k\max_{[b_1,b_2]}p+O(\eps^{k+1})$. Let $K>\max(b_c,b_2)$, $q\in[b_1\eps,b_2\eps]$. For $\eps$ small enough, $b=\sigma^2q/\eps$ belongs to $[\sigma^2b_1,\sigma^2b_2]$ and $b\le K$, so~\eqref{eq:local-profile-upper} gives $g(q,\tau)\le\max\{\eps^kp(b)+C\eps^{k+1},-c\,\eps^2\}$. Since $\sigma^2=1+O(\eps)$, we have $p(b)\le\max_{[b_1,b_2]}p+C\eps$, which is positive because $b_1<b_c$. 

For the lower bound, we again focus near the maximum. We let $b^*<b_c$ be the point of $[b_1,b_2]$ where $p$ is maximal, and let $C_0$ be such that $|q(\nu_V)-\eps V|\le C_0\eps^2$ for $V$ near $b^*$ (Proposition~\ref{thm:lower}). The point $V_\eps$ of $[b_1+C_0\eps,b_2-C_0\eps]$ closest to $b^*$ satisfies $q(\nu_{V_\eps})\in[b_1\eps,b_2\eps]$ and $|V_\eps-b^*|\le C_0\eps$, so applying Lemma~\ref{lem:dual} and Proposition~\ref{thm:lower}, we get:
\[
g\big(q(\nu_{V_\eps}),\eps T_{V_\eps}\big)\ \ge\ F(\nu_{V_\eps},\eps T_{V_\eps})\ \ge\ \eps^kp(V_\eps)-C\eps^{k+1}\ \ge\ \eps^kp(b^*)-C\eps^{k+1}.
\]

To prove (b), we show that $g(q,\tau)\le-c\,\eps^2$ for all $q\in[\vartheta\eps,r]$ and $\tau\in[0,\sigma^2]$, when $\vartheta>b_c$ and $r\le r_0$. Fix $K\in(b_c,\vartheta)$, let $\beta_0$, $\eps_0$ and $c$ be given by Proposition~\ref{prop:sharpupper}, and let $r_0\in(0,\bar s)$ be such that $(1+\eps_0)^2r_0\le\beta_0$. Every $q\in[\vartheta\eps,r]$ then satisfies $K\eps<\sigma^2q\le\beta_0$, so~\eqref{eq:local-profile-upper} gives the bound.

For (c), the same bound must hold for all $q\ge\vartheta\eps$, without restriction on $r$. Under the assumptions of Theorem~\ref{thm:sharp}, \eqref{eq:local-profile-upper} holds for all $q>0$, so the condition $\sigma^2q\le\beta_0$ is not needed in the argument above.
\end{proof}

\section{Discussion and open problems}\label{sec:disc}
In this paper, we provide a mathematically rigorous derivation of the complexity of the random neural network~\eqref{eq:model}, which
is the exponential growth rate of the expected number of equilibria. Our method relies on the Kac--Rice formula, and on expressing the 
complexity as a variational problem. The approach allows deriving near the loss of stability at the origin an equivalent of the complexity 
as a function of the behavior of the nonlinearity at the origin. In particular, we recover the cubic complexity $(\frac23)^4(\sigma-1)^3+
O((\sigma-1)^4)$ for $\sigma>1$ as derived by~\cite{Stubenrauch} for $S=\tanh$ with statistical physics methods. Our results are valid for 
fixed points located at a fixed distance of the origin, and since this distance is arbitrary, the results are sharp in the limit $n\to\infty$ (but not valid
in a neighborhood that shrinks with $n$). From the phenomenological viewpoint, the complexity $\Sigma(\sigma)$ changes sign at $\sigma=1$. It is negative and of order $(\sigma-1)^2$ below the transition, so that equilibria at a fixed distance from the origin are exponentially rare. Above the transition, it vanishes cubically, as $(\frac23)^4(\sigma-1)^3$, when $S''(0)=0$ and $S'''(0)<0$, and quadratically when $S''(0)\neq0$ and $\Delta>0$. A cubic law is unusual for a count of all equilibria and worth discussing further. Previous works in isotropic models
 (gradient or not) or Lotka--Volterra systems~\cite{Ros1} found that the complexity of the total number of critical points vanishes quadratically, while cubic complexities were reported when counting \emph{local minima} only in isotropic models~\cite{Fyodorov04,FW07,BBM2} which had been related to the statistics of the smallest eigenvalue of the Hessian~\cite{FN}, a problem where third order transitions had been reported before~\cite{GW,Wadia,MS,CFLV,ATW}. The cubic law we derived here did not rely on such constraints on the spectrum of the Jacobian, and it is unclear whether the two mechanisms are related. 

The cubic law we found can be interpreted as a compensation arising between terms in the Kac--Rice formula. In the isotropic models
studied in the literature, the Jacobian determinant and the density that arise in the Kac--Rice formula were decoupled, allowing estimation of the 
complexity only through the growth rate of the determinant. In the model~\eqref{eq:model}, these two terms are not decoupled, and while the 
determinant still grows quadratically after the transition, the presence of a solution $x=JS(x)$ becomes exponentially unlikely, and it turns out 
that its decay rate is quadratic and cancels the growth rate of the determinant at order $(\sigma-1)^2$. This compensation can be understood heuristically through Stein's identity~\cite{Stein}. Assume that the coordinates of the equilibria that dominate the expected count are approximately Gaussian, $y\sim\mathcal N(0,v)$ with $v$ small. For such a density, the leading term of the complexity maximized in $\tau$  is given by~\eqref{eq:F2}
\begin{equation}\label{eq:stein-F}
F\ \simeq\ \tfrac14\big(\gamma_{\det}-1\big)_+^2-\tfrac14\big(\gamma_\rho-1\big)^2 ,
\end{equation}
with $\gamma_\rho=\sigma^2\E[S(y)^2]/v$ and $\gamma_{\det}=\sigma^2\E[S'(y)^2]$. The first term is again the classical quadratic growth
rate of the determinant and the second one the decay rate of the constraint. Expanding the squares around the identity, we have
\begin{gather*}
\E[S'(y)^2]=1+2\,\E[S'(y)-1]+\E\big[(S'(y)-1)^2\big],\\
\frac{\E[S(y)^2]}{v}=1+\frac{2\,\E[y\,(S(y)-y)]}{v}+\frac{\E\big[(S(y)-y)^2\big]}{v}.
\end{gather*}
By Stein's identity $\E[y\,S(y)]=v\,\E[S'(y)]$, the two middle terms coincide, whatever the nonlinearity. Hence $F\simeq\frac14(\gamma_{\det}-\gamma_\rho)(\gamma_{\det}+\gamma_\rho-2)$, with
\begin{equation}\label{eq:stein-D}
\gamma_{\det}-\gamma_\rho=\sigma^2\Big(\E\big[(S'(y)-1)^2\big]-\frac{\E\big[(S(y)-y)^2\big]}{v}\Big).
\end{equation}
To leading order, the second factor is $\gamma_{\det}+\gamma_\rho-2=4(\sigma-1)-\Delta\,v$, and the difference~\eqref{eq:stein-D} is $s_2^2\,v$ if $S''(0)\neq0$ and $12\,s_3^2\,v^2$ if $S''(0)=0$. Therefore
\[
F\ \simeq\ s_2^2\,v\,\Big(\sigma-1-\frac\Delta4\,v\Big)\quad\text{if }S''(0)\neq0,\qquad F\ \simeq\ 12\,s_3^2\,v^2\,\big(\sigma-1+3s_3v\big)\quad\text{if }S''(0)=0 .
\]
Maximizing over $v$ gives a variance $v$ proportional to $\sigma-1$, and a complexity that is quadratic in $\sigma-1$ in the first case and cubic in the second, as in Theorem~\ref{thm:shape}.

Like the hypotheses formulated in the theorems, these heuristic calculations show that symmetry is not necessarily required to obtain a cubic law;
all that matters is the first few derivatives of the nonlinearity at the origin. These conditions of course require regularity, and we do not expect the 
same results to extend to, e.g., odd sigmoids that are not regular. As an example relevant for applications, we expect for instance that the complexity 
for the piecewise-linear sigmoid $S(y)=y$ on $[-1,1]$ and constant outside will be quadratic. Indeed, for that function, 
$(S'(y)-1)^2$ is the indicator function of $\{|y|>1\}$, so that $\E[(S'(y)-1)^2]=P[\vert y\vert>1]$, while $\E[(S(y)-y)^2]/v$ is proportional to $v\,P[\vert y\vert>1]$, and for $v$ small, equation~\eqref{eq:stein-F} becomes
\[
F\ \simeq\ P[\vert y\vert>1]\,\Big(\sigma-1-\frac34\,P[\vert y\vert>1]\Big)
\]
which is maximal when $P[\vert y\vert>1]=\frac23(\sigma-1)$, where it is equal to $\frac13(\sigma-1)^2$. These heuristics thus suggest that the complexity is quadratic, and we expect equilibria to be far away from the origin. These calculations are formal (this $S$ is not smooth, and $S^2$ attains its supremum on a set of positive Lebesgue measure, which \textbf{(A)} excludes), and we leave the extension of Theorem~\ref{thm:A} to non-smooth nonlinearities for future work.

In classical random neural network systems, the maximal Lyapunov exponent of~\eqref{eq:model} vanishes quadratically at
$\sigma=1$~\cite{SCS}. The complexity and the Lyapunov exponent thus vanish at the same point but with different exponents, and the
monotonic relationship between these exponents discussed in~\cite{WT} remains accurate (although the complexity derived there was inaccurate)
and this coincidence still lends itself to the same interpretation as the observed phenomena on the Fakir bed dynamics of~\cite{WT}, in which chaotic trajectories wander among exponentially many unstable equilibria. 

Finally, we underline that the method developed here is not specific to model~\eqref{eq:model}. It applies to any situation where (i) the Jacobian,
conditionally on the constraint, is the sum of a deterministic matrix and of a Gaussian matrix with independent rows multiplied by a deterministic 
matrix, and  (ii) where the integrand in the Kac--Rice formula depends on the point only through averages over its coordinates, which allows turning the integral over $\R^n$ into a variational problem over measures on the real line. These conditions cover various situations that are of
interest in applications, and we mentioned some of these in the introduction. They should extend to cases where there is a deterministic component 
in the coupling matrix, or to coefficients whose variances are just identical within sub-populations but distinct across these, or whose nonlinearity
depends on the population, when the neurons are driven {by} external inputs. Of course, in each case, the deterministic
matrix to which Theorem~\ref{thm:C} is applied changes, and the associated variational problem will differ, but we expect that the two steps of 
the proof should remain valid to allow writing the expected number of equilibria of these models as a variational problem of the same type as in Theorem~\ref{thm:A}. There is no reason to assume however that {the} behavior of these systems near the loss of stability will be 
the same as here, and the heuristic discussion above suggests that the order of the transition will be determined by the difference between the
growth of the determinant and decay related to the constraint.

These results only describe a part of the picture on the problem of the complexity of neural networks. They provide only estimates on 
the expected number of equilibria, and do not provide any information about its typical value. Compared to other results with different 
structures, since we do not have sufficiently detailed descriptions of the spectrum of the Jacobian, our method does not allow distinguishing 
equilibria according to their index. Finally, our results require that the couplings are Gaussian and  independent, and do not cover situations with
correlated couplings, such as the partially symmetric networks of~\cite{Sherf} (in these cases, the rows of the Jacobian are then no longer 
independent and our proofs no longer hold). Furthermore, our approach does not provide detailed information on the location of the equilibria, 
their stability and their relation with the trajectories, which are remarkably described in~\cite{Stubenrauch} using theoretical physics arguments.

\begin{appendix}
\section{Determinants of Gaussian perturbations of deterministic matrices: proof of Theorem~\ref{thm:C}}\label{sec:selfavg}

We prove in this section the three statements of Theorem~\ref{thm:C}, in the order they are stated. The formula~\eqref{eq:thmC-moment} is an exact computation that relies on expanding the determinant in the columns of the matrix. The upper bound in~\eqref{eq:thmC-selfavg} relies on Chebyshev's inequality. The lower bound in~\eqref{eq:thmC-selfavg} requires more work, and relies on the fact that $A+G$ has few small singular values. 

{We first prove the second moment formula~\eqref{eq:thmC-moment}. We write $N=A+GB$ and start by reducing to the case $\Gamma:=B^TB=I_m$.} Matrices ${B}$ with $\Gamma$ invertible are dense in $\R^{n\times m}$ and both sides of the identity {depend} continuously on the coefficients of ${B}$ (as polynomials). It is thus enough to prove the identity for $\Gamma$ invertible. Multiplying $N$ by $\Gamma^{-1/2}$ on the right multiplies $\E[\det(N^TN)]$ and all the $c_k$ by $\det(\Gamma)^{-1}$, so leaves the identities unchanged; it changes the matrix $A$ into a distinct deterministic matrix, and the random part of the new matrix has {an} identity covariance. We can thus assume $\Gamma=I_m$, that is, that $N=A+H$ where $A$ is deterministic and where the columns of $H$ are i.i.d.\ $\mathcal N(0,s^2I_n)$.

{We next expand $\det(N^TN)$ in the columns $a_j+h_j$ of $N$, where $a_j$ and $h_j$ are the columns of $A$ and $H$.} For $K\subset\{1,\dots,m\}$ let $N^K$ be the matrix whose $j$-th column is $a_j$ if $j\in K$ and $h_j$ otherwise. By multilinearity of the determinant,
$\det(N^TN)=\sum_{K,K'}\det\big((N^K)^TN^{K'}\big)$. If $K\ne K'$, some $h_j$ appears in exactly one of the two matrices; the term is then odd
in $h_j$ and has zero expectation. Hence
\[
\E[\det(N^TN)]=\sum_{K}\E\big[\det\big((N^K)^TN^K\big)\big].
\]
It remains to compute each term. Fix $K$ with $|K|=m-k$. The matrix $(N^K)^TN^K$ is the Gram matrix of the columns $a_j$, $j\in K$, and $h_j$, $j\notin K$. Its determinant does not change when each $h_j$ is replaced by its projection $\tilde h_j$ on the orthogonal complement of $\mathrm{span}(a_j,\,j\in K)$, and the Gram matrix is then block diagonal:
\[
\det\big((N^K)^TN^K\big)=\det\big((A^TA)_{KK}\big)\cdot\det\big(\langle\tilde h_i,\tilde h_j\rangle_{i,j\notin K}\big),
\]
where $(A^TA)_{KK}$ is the Gram matrix of the $a_j$, $j\in K$. When the first factor is non-zero, the $\tilde h_j$ are $k$ independent $\mathcal N(0,s^2I)$ vectors in dimension $n-m+k$. Their Gram determinant is a product of independent variables with distributions $s^2\chi^2_{n-m+k},\dots,s^2\chi^2_{n-m+1}$, so its expectation is $s^{2k}(n-m+k)!/(n-m)!$. Therefore
\[
\E[\det(N^TN)]=\sum_{k=0}^ms^{2k}\,\frac{(n-m+k)!}{(n-m)!}\sum_{|K|=m-k}\det\big((A^TA)_{KK}\big),
\]
and the inner sum is the coefficient $c_k$ of $t^k$ in $\det(A^TA+tI_m)$. It is non-negative since $A^TA$ is positive semidefinite. This completes the proof of~\eqref{eq:thmC-moment}.

We now prove~\eqref{eq:thmC-selfavg}. Here $A\in\R^{n\times n}$ is deterministic, $G\in\R^{n\times n}$ has i.i.d.\ $\mathcal N(0,s^2)$ entries with $s^2=\sigma^2/n$, and $N=A+G$. The upper bound holds with probability at least $1-1/n$ since, by Chebyshev's inequality, $\mathbb P\big(\det(N)^2\ge n\,\E[\det(N)^2]\big)\le\frac1n$.

For the lower bound, we compare $\log\det(N)^2$ with a regularized version:
\[
F_\eta=\log\det(N^TN+\eta^2I)=\sum_{i=1}^n\log(\zeta_{(i)}^2+\eta^2),\qquad \eta\in(0,1),
\]
where $\zeta_{(1)}\le\dots\le\zeta_{(n)}$ are the singular values of $N$. The function $F_\eta$ is Lipschitz in the entries of $G$, so, by Gaussian concentration, it is close to its mean with high probability, and its mean is controlled from below by $\log\E[\det(N)^2]$ since $\det(N)^2\le e^{F_\eta}$. The difference
\[
F_\eta-\log\det(N)^2=\sum_{i=1}^n\log\Big(1+\frac{\eta^2}{\zeta_{(i)}^2}\Big)
\]
is small provided the singular values of $N$ are not too small. We handle this using a method proposed by Tao and Vu~\cite{TV10}, and bounding the smallest singular value using~\cite{SST}.

\begin{lemma}\label{lem:sv}
There exists a universal constant $c_*>0$ such that, with $k_0=\lceil(3/c_*)\log n\rceil$, with probability at least $1-2/n$: (a) $\zeta_{(1)}\ge s\,n^{-5/2}$; (b) $\zeta_{(i)}\ge\dfrac{s\,i}{4\sqrt{2n}}$ for all $2k_0\le i\le n$.
\end{lemma}
\begin{proof}
For $M$ a matrix with $p\le n$ linearly independent columns $M_1,\dots,M_p\in\R^n$ and singular values $\zeta_{(1)}(M)\le\dots\le\zeta_{(p)}(M)$, Schur's complement formula~\cite{HJ} assures that the $j$-th diagonal entry of $(M^TM)^{-1}$ is $\mathrm{dist}(M_j,H_j)^{-2}$, where $\mathrm{dist}$ is the Euclidean distance and $H_j$ is the span of the columns of $M$ other than $M_j$, so that
\begin{equation}\label{eq:negmoment}
\sum_{i=1}^{p}\zeta_{(i)}(M)^{-2}=\mathrm{tr}\,\big(M^TM\big)^{-1}=\sum_{j=1}^{p}\mathrm{dist}(M_j,H_j)^{-2}.
\end{equation}

We apply this to the matrix $N^{(k)}$ formed by the first $n-k$ columns of $N$, with $k=0$ for (a) and $k_0\le k\le n/2$ for (b). For $j\le n-k$, let $H^{(k)}_j$ be the span of the columns of $N^{(k)}$ other than $N_j$, which has almost surely codimension $k+1$. The column $N_j$ is the sum of a deterministic vector and of a vector $g_j\sim\mathcal N(0,s^2I_{n})$ independent of $H^{(k)}_j$. Its distance to $H^{(k)}_j$ is thus the norm of a centered Gaussian vector of covariance $s^2I_{k+1}$ shifted by a fixed vector, and such a shift does not increase the probability of a centered ball~\cite{Anderson}. Hence, for every $u\ge0$,
\begin{equation}\label{eq:distbound}
\mathbb P\big(\mathrm{dist}(N_j,H^{(k)}_j)^2\le s^2u\big)\ \le\ \mathbb P\big(\chi^2_{k+1}\le u\big).
\end{equation}

To prove (a), we take $k=0$. The density of $\chi^2_1$ is bounded by $1/\sqrt{2\pi x}$, so $\mathbb P(\chi^2_1\le u)\le\sqrt u$, and~\eqref{eq:distbound} with $u=n^{-4}$ gives $\mathbb P\big(\mathrm{dist}(N_j,H^{(0)}_j)\le s\,n^{-2}\big)\le n^{-2}$. Summing over the $n$ columns, with probability at least $1-1/n$ we have $\mathrm{dist}(N_j,H^{(0)}_j)>s\,n^{-2}$ for all $j\le n$, and~\eqref{eq:negmoment} gives
\[
\zeta_{(1)}^{-2}\ \le\ \sum_{j=1}^{n}\mathrm{dist}(N_j,H^{(0)}_j)^{-2}\ \le\ \frac{n^5}{s^2}.
\]

To prove (b), we use that $\E[e^{-\chi^2_d/2}]=2^{-d/2}$, so that, by Markov's inequality,
\[
\mathbb P\big(\chi^2_d\le d/2\big)\le e^{d/4}\,2^{-d/2}=e^{-c_*d},\qquad c_*=\tfrac12\log2-\tfrac14>0 .
\]
For $k\ge k_0$,~\eqref{eq:distbound} with $u=(k+1)/2$ then gives
\[
\mathbb P\Big(\mathrm{dist}(N_j,H^{(k)}_j)^2\le \tfrac{s^2(k+1)}2\Big)\le e^{-c_*(k+1)}\le n^{-3}
\]
by definition of $k_0$. There are at most $n^2$ pairs $(j,k)$, so, summing on those pairs, we get that with probability at least $1-1/n$, $\mathrm{dist}(N_j,H^{(k)}_j)^2>s^2(k+1)/2$ for all $k_0\le k\le n/2$ and $j\le n-k$. On this event,~\eqref{eq:negmoment} gives
\[
k\,\zeta_{(k)}(N^{(k)})^{-2}\ \le\ \sum_{i=1}^{n-k}\zeta_{(i)}(N^{(k)})^{-2}\ \le\ \frac{2(n-k)}{s^2(k+1)}\ \le\ \frac{2n}{s^2k},
\]
that is, $\zeta_{(k)}(N^{(k)})\ge sk/\sqrt{2n}$. Since $N^{(k)T}N^{(k)}$ is the principal submatrix of $N^TN$ obtained by deleting its last $k$ rows and columns, the Poincar\'e separation theorem~\cite{HJ} gives $\zeta_{(k)}(N^{(k)})\le\zeta_{(2k)}$, hence $\zeta_{(2k)}\ge sk/\sqrt{2n}$. Finally, for $2k_0\le i\le n$ and $k=\lfloor i/2\rfloor\ge i/4$, we get
\[
\zeta_{(i)}\ \ge\ \zeta_{(2k)}\ \ge\ \frac{s\,i}{4\sqrt{2n}} .
\]
The events used for (a) and (b) hold together with probability at least $1-2/n$.
\end{proof}

With this result, we can complete the proof of~\eqref{eq:thmC-selfavg}, which as outlined above relies on Gaussian concentration for Lipschitz functions, applied to $F_\eta$. To estimate the Lipschitz constant with respect to the entries of $N$, we compute its gradient $\nabla F_\eta=2N(N^TN+\eta^2I)^{-1}$, whose norm is:
\[
\|\nabla F_\eta\|^2=4\sum_i\frac{\zeta_{(i)}^2}{(\zeta_{(i)}^2+\eta^2)^2}\le\frac {n}{\eta^2},
\]
since $4x\eta^2\le(x+\eta^2)^2$ for $x\ge0$. Hence $F_\eta$ is $(\sqrt n/\eta)$-Lipschitz in the entries of $G$, and since $G=(\sigma/\sqrt n) Z$ for $Z$ a Gaussian matrix with entries $\sim N(0,1)$, $F_\eta$ is $(\sigma/\eta)$-Lipschitz as a function of $Z$. Standard results on concentration~\cite[Theorems~5.5 and~5.6]{BLM} give, for $u>0$,
\[
\E\big[e^{F_\eta-\E[F_\eta]}\big]\le e^{\sigma^2/(2\eta^2)}\qquad\text{and}\qquad\mathbb P\big(F_\eta\le\E[F_\eta]-u\big)\le e^{-u^2\eta^2/(2\sigma^2)}.
\]
Since $\det(N)^2=\prod_i\zeta_{(i)}^2\le\prod_i(\zeta_{(i)}^2+\eta^2)=e^{F_\eta}$, the first bound gives $\E[F_\eta]\ge\log\E[\det(N)^2]-\sigma^2/(2\eta^2)$. Using Lemma~\ref{lem:sv} bound (a) of $\zeta_{(i)}$ for $i<2k_0$ and (b) for $i\ge2k_0$, we get:
\[
\begin{aligned}
F_\eta-\log\det(N)^2\ &\le\ 2k_0\log\Big(1+\frac{n^5\eta^2}{s^2}\Big)+\sum_{i\ge1}\log\Big(1+\frac{a^2}{i^2}\Big)\\
&\le\ 2k_0\log\Big(1+\frac{n^5\eta^2}{s^2}\Big)+\frac{4\sqrt2\pi}{\sigma}\,\eta n ,
\end{aligned}
\]
with $a=4\sqrt{2n}\,\eta/s=4\sqrt2\,\eta n/\sigma$, since $\sum_{i\ge1}\log(1+a^2/i^2)\le\int_0^\infty\log(1+a^2/t^2)\,dt=\pi a$.

We take $\eta=n^{-1/3}$ and $u=n^{2/3}$. The bounds of Lemma~\ref{lem:sv} and the inequality $F_\eta\ge\E[F_\eta]-u$ hold together with probability at least $1-2/n-e^{-n^{2/3}/(2\sigma^2)}$, which is at least $1-3/n$ for $n$ large enough, and then
\[
\log\det(N)^2\ \ge\ \log\E[\det(N)^2]-\Big(\frac{\sigma^2}{2}+1+\frac{4\sqrt2\pi}{\sigma}\Big)n^{2/3}-2k_0\log\big(1+n^{16/3}/\sigma^2\big),
\]
and, since $k_0$ grows as $\log(n)$, the last term is of order $(\log n)^2$. This proves the lower bound in~\eqref{eq:thmC-selfavg} with probability at least $1-3/n$. Since the upper bound holds with probability at least $1-1/n$, both inequalities of~\eqref{eq:thmC-selfavg} hold with probability at least $1-4/n$.

We now complete the proof of~\eqref{eq:thmC-L1L2}. The upper bound of that inequality is a direct application of the Cauchy--Schwarz inequality. For the lower bound, assume first that $B$ is invertible, so that $|\det(A+GB)|=|\det B|\,|\det(AB^{-1}+G)|$. For $n\ge n_0$, the lower bound in~\eqref{eq:thmC-selfavg} applied to $AB^{-1}+G$ holds with probability at least $1-3/n\ge\frac12$, after increasing $n_0$, hence
\[
\E\big[|\det(AB^{-1}+G)|\big]\ \ge\ \tfrac12\,e^{-Cn^{2/3}/2}\,\big(\E[\det(AB^{-1}+G)^2]\big)^{1/2},
\]
and multiplying by $|\det B|$ gives the lower bound. This inequality is proven for non-invertible $B$ by density, since both sides of the inequality are continuous in $B$, and since the constants $C$ and $n_0$ do not depend on $A$ and $B$. This completes the proof of Theorem~\ref{thm:C}.

\section{Proof of Proposition~\ref{prop:window}}

\subsection{Upper bound}\label{append:UpperBoud}
We show here that
\begin{equation}\label{eq:upper-claim}
\limsup_{n\to\infty}\frac1n\log\E[N_n(\delta,r)]\ \le\ \sup_{\delta\le q\le r,\ 0\le\tau\le\sigma^2}g(q,\tau)
\end{equation}
with $g(q,\tau)=\inf_{\lambda\in\R}\Psi(q,\tau,\lambda)$. 
In this appendix, $C$ and $c$ denote positive constants whose value may change from line to line. They do not depend on $n$ and $x$, nor on the parameter $\eta$ of Section~\ref{Appendix:CondLower}.

Since $q_n\le\bar s$, we have for any $r>\bar s$, $N_n(\delta,r)=N_n(\delta,\bar s)$, so we assume in the sequel that $r\leq \bar s$\footnote{This does not change the right-hand side of~\eqref{eq:upper-claim}, since $g=-\infty$ for $q\ge\bar s$ by Proposition~\ref{prop:dualeq}(b).}. Combining the Kac--Rice formula of Proposition~\ref{prop:KR} applied to the set $\{\delta\le q_n\le r\}$ with the formula for the density \eqref{eq:dens} and Proposition~\ref{prop:UpperLowerdet}, we have, for $n$ large enough
\begin{equation}\label{eq:KRupper}
\E[N_n(\delta,r)]\le\sqrt{3n}\int_{\{\delta\le q_n(x)\le r\}}(2\pi\sigma^2q)^{-n/2}e^{-\frac{|x|^2}{2\sigma^2q}}\Big(1+\frac{L|x|}{|S(x)|}\Big)^2e^{n\Phi(\hat{\mu}_n^x)}dx
\end{equation}
where $q=q_n(x)$. It is highly nontrivial to evaluate the integral at this level of generality, and our strategy is to express the integrand as a product of functions depending on a single coordinate, so the integral can be estimated as a product of one-dimensional integrals. However, (i) the prefactor (term before the exponential of $n\Phi$), (ii) the maximum over $\tau$ in the definition of $\Phi$ and (iii) the dependence of the domain of integration on $q_n(x)$ are not given by a product of single-coordinate functions. 

We start with the prefactor (issue i). Let $y=|x|^2/|S(x)|^2$, so that $|x|^2/(2\sigma^2q)=ny/(2\sigma^2)$ since $|S(x)|^2=nq$. The function $(1+L\sqrt y)^2e^{-y/(2\sigma^2)}$ is bounded on $[0,\infty)$, so writing $e^{-ny/(2\sigma^2)}=e^{-y/(2\sigma^2)}e^{-(n-1)y/(2\sigma^2)}$ we get
\[
\Big(1+\frac{L|x|}{|S(x)|}\Big)^2e^{-\frac{|x|^2}{2\sigma^2q}}\ \le\ C\,e^{-(1-\frac1n)\frac{|x|^2}{2\sigma^2q}},
\]
which no longer has a prefactor, but still depends on $x$ through $q=q_n(x)$.

We now work on the maximum over $\tau$ (issue ii) defining $\Phi$ in equation~\eqref{eq:Phi}. That maximum is attained for some $\tau^* \in [0,\sigma^2]$ (that depends on $x$). Let $\tau_l=l/n$, $0\le l\le\sigma^2n$, be the nearest point of the grid below $\tau^*$. Replacing $\tau^*$ by $\tau_l$ increases the term $-n\tau/(2\sigma^2)$ and lowers the logarithmic term by at most $L^2/2$ since $|S'|\le L$. Hence $e^{n\Phi}$ is at most $e^{L^2/2}$ times the product associated with $\tau_l$, and since the index $l$ depends on $x$, a sum over all the points of the grid provides an upper bound:
\[
e^{n\Phi(\hat{\mu}_n^x)}\ \le\ e^{L^2/2}\sum_l\ \prod_{i=1}^n\Big(\sqrt{1+\tau_lS'(x_i)^2}\;e^{-\tau_l/(2\sigma^2)}\Big),
\]
which is again a product on the coordinates. 

Finally, we lift the difficulty on the shape of the domain of integration (issue iii) by slicing it according to the value of $q_n(x)$. Let $a_j=\delta(1+\frac1n)^j$ and $A_j=\{a_j\le q_n(x)\le a_{j+1}\}$, for $j\ge0$ with $a_j< r$. On $A_j$, with $b_j=a_{j+1}/(1-\frac1n)$,
\[
(2\pi\sigma^2q)^{-\frac n2}e^{-(1-\frac1n)\frac{|x|^2}{2\sigma^2q}} \mathbbm{1}_{A_j}(x) \ \le\ (2\pi\sigma^2a_j)^{-\frac n2}\,e^{-\frac{|x|^2}{2\sigma^2b_j}} \mathbbm{1}_{A_j}(x){.}
\]
The function is now a product according to the coordinates, but not the indicator function. We lift this issue noting that, for every $\lambda\in\R$,
\[
\mathbbm 1_{A_j}(x)\ \le\ \exp\Big(-\lambda\sum_{i=1}^n\big(S(x_i)^2-a_j^\lambda\big)\Big),\qquad
a_j^\lambda=\begin{cases}a_{j+1}&\text{if }\lambda\ge0,\\ a_j&\text{if }\lambda<0,\end{cases}
\]
since the exponent is $-\lambda n\,(q_n(x)-a_j^\lambda)\ge0$ on $A_j$.

All the factors are now products over the coordinates. Inserting these three bounds in~\eqref{eq:KRupper}, the integrand is bounded by a sum over $(j,l)$ of products over the coordinates, with a parameter $\lambda\in\R$ that we can choose freely for each $(j,l)$:
\[
\begin{aligned}
\E[N_n(\delta,r)]\ \le\ {}&C\sqrt n\,\sum_{j,l}\ \int_{\R^n}\prod_{i=1}^n\bigg[\frac{\sqrt{1+\tau_lS'(x_i)^2}}{\sqrt{2\pi\sigma^2a_j}}\\
&\times\exp\Big(-\frac{x_i^2}{2\sigma^2b_j}-\lambda\big(S(x_i)^2-a_j^\lambda\big)-\frac{\tau_l}{2\sigma^2}\Big)\bigg]dx .
\end{aligned}
\]
Each integral is the $n$-th power of a one-dimensional integral, which we compute with the change of variable $y=\sigma\sqrt{b_j}\,z$:
\[
\int_\R\frac{\sqrt{1+\tau_lS'(y)^2}}{\sqrt{2\pi\sigma^2a_j}}\,e^{-\frac{y^2}{2\sigma^2b_j}-\lambda(S(y)^2-a_j^\lambda)-\frac{\tau_l}{2\sigma^2}}dy
=\sqrt{\frac{b_j}{a_j}}\;e^{\lambda(a_j^\lambda-b_j)}\,e^{\Psi(b_j,\tau_l,\lambda)} ,
\]
by the definition~\eqref{eq:Psi} of $\Psi$ at $q=b_j$. Hence
\[
\E[N_n(\delta,r)]\ \le\ C\sqrt n\,\sum_{j,l}\Big[\sqrt{b_j/a_j}\;e^{\lambda(a_j^\lambda-b_j)}\Big]^n e^{n\Psi(b_j,\tau_l,\lambda)} .
\]
Since $b_j/a_j\le1+C/n$ and $|a_j^\lambda-b_j|\le C/n$, the bracket raised to the power $n$ is at most $C\,e^{C|\lambda|}$. We fix $\Lambda>0$ and take, in each term, the value of $\lambda\in[-\Lambda,\Lambda]$ that minimizes $\Psi(b_j,\tau_l,\cdot)$. Since the sum has at most $Cn^2$ terms, this gives
\[
\E[N_n(\delta,r)]\ \le\ C\,n^{5/2}\,\max_{j,l}\,e^{n\,g_\Lambda(b_j,\tau_l)},\qquad\text{where}\quad g_\Lambda(q,\tau)=\min_{|\lambda|\le\Lambda}\Psi(q,\tau,\lambda)
\]
and $C$ depends on $\Lambda$. The points $(b_j,\tau_l)$ lie within distance $C/n$ of the compact set $K=[\delta, r]\times[0,\sigma^2]$, and $g_\Lambda$ is continuous (since $\Psi$ is continuous by dominated convergence, $S$ and $S'$ being bounded and continuous), hence uniformly continuous in a neighborhood of $K$. Therefore $\max_{j,l}g_\Lambda(b_j,\tau_l)\le\max_Kg_\Lambda+o(1)$ as $n\to\infty$, and
\[
\limsup_{n\to\infty}\frac1n\log\E[N_n(\delta,r)]\ \le\ \max_Kg_\Lambda\qquad\text{for every }\Lambda>0 .
\]
The functions $g_\Lambda$ are continuous on the compact set $K$ and decrease to $g$ as $\Lambda\to\infty$, so by compactness $\max_Kg_\Lambda$ decreases to $\sup_Kg$, which proves~\eqref{eq:upper-claim}.

\subsection{Lower bound}\label{Appendix:CondLower}

We prove here the lower bound in Proposition~\ref{prop:window}, that:
\begin{equation}\label{eq:lower-claim}
\liminf_{n\to\infty}\frac1n\log\E[N_n(\delta,r)]\ \ge\ \sup_{\delta\le q\le r,\ 0\le\tau\le\sigma^2}g(q,\tau).
\end{equation}

As above, we assume $r\le\bar s$, and fix $\tau\in[0,\sigma^2]$ and $q\in[\delta,r]$ with $q<\bar s$. Since $g=-\infty$ for $q=\bar s$ by Proposition~\ref{prop:dualeq}(b), it suffices to prove the bound for such $q$. Proposition~\ref{prop:dualeq}(a) provides a density $\nu^*$ with $q(\nu^*)=q$ and $F(\nu^*,\tau)=g(q,\tau)$, so it suffices to show that
\begin{equation}\label{eq:lower-point}
\liminf_{n\to\infty}\frac1n\log\E[N_n(\delta,r)]\ \ge\ F(\nu^*,\tau) .
\end{equation}
Applying the Kac--Rice formula of Proposition~\ref{prop:KR}, for every measurable set $U_n\subset\{\delta\le q_n\le r\}$,
\begin{equation}\label{eq:lower-three}
\E[N_n(\delta,r)]\ \ge\ \mathrm{Leb}(U_n)\ \inf_{x\in U_n}p_x(0)\ \inf_{x\in U_n}\E[|\det(A_0+\tilde JB)|] .
\end{equation}
To make the right-hand side close to $F(\nu^*,\tau)$, we choose the set $U_n$ of configurations that make relevant quantities close to their statistical values for $\nu^*$. In detail, fix $\eta>0$ and let $\xi(y)=S(y)^2-yS(y)S'(y)$, so that $1-v\cdot x=\sum_i\xi(x_i)/|S(x)|^2$ is the quantity that controls the lower bound of Proposition~\ref{prop:UpperLowerdet}. Let $U_n$ be the set of $x\in\R^n$ such that $\delta\le q_n(x)\le r$, $|\sum_i\xi(x_i)|\ge1$, and such that the empirical averages
\[
\frac1n\sum_iS(x_i)^2,\qquad\frac1n\sum_ix_i^2,\qquad\frac1n\sum_i\log\big(1+\tau S'(x_i)^2\big),\qquad\frac1n\sum_i\log\nu^*(x_i)
\]
are within a distance $\eta$ of their means under $\nu^*$, which are $q$, $m_2(\nu^*)$, $\int\log(1+\tau S'^2)d\nu^*$ and $-H(\nu^*)$. We first show that $U_n$ is large enough, that is, that $\nu^{*\otimes n}(U_n)$ is bounded away from $0$. This is true because all conditions on averages have probabilities tending to $1$ by the law of large numbers, and the condition $\delta\le q_n\le r$ has probability either tending to $1$ if $\delta<q<r$ by the law of large numbers or to $\frac12$ by the central limit theorem if $q=\delta$ or $q=r$. Finally, $\xi$ is continuous and not identically $0$ (otherwise $S(y)^2/y^2$ would be constant) and $\nu^*>0$, so the condition $|\sum_i\xi(x_i)|\ge1$ has probability tending to $1$, by the law of large numbers if $\int\xi\,d\nu^*\ne0$ and by the central limit theorem otherwise. All of these observations imply that $\nu^{*\otimes n}(U_n)$ is, asymptotically, at least $1/2$, and is thus bounded away from $0$ for $n$ large enough.

We next bound the three factors of~\eqref{eq:lower-three}. Since $\prod_i\nu^*(x_i)\le e^{-n(H(\nu^*)-\eta)}$ on $U_n$, we have $\mathrm{Leb}(U_n)\ge e^{n(H(\nu^*)-\eta)}\,\nu^{*\otimes n}(U_n)$. By~\eqref{eq:dens}, $\frac1n\log p_x(0)\ge-\frac12\log(2\pi\sigma^2q)-\frac{m_2(\nu^*)}{2\sigma^2q}-C\eta$ on $U_n$. Finally, $|1-v\cdot x|\ge1/(n\bar s)$ and $|x||v|\le C$ on $U_n$, so $\rho(x)\ge c/n$ and Proposition~\ref{prop:UpperLowerdet} gives, for $n$ large enough,
\[
\E[|\det(A_0+\tilde JB)|]\ \ge\ \frac{c}{n^2}\exp\Big(n\Big[\frac12\int\log(1+\tau S'^2)d\nu^*-\frac{\tau}{2\sigma^2}-\frac\eta2\Big]-Cn^{2/3}\Big).
\]
Inserting these three bounds in~\eqref{eq:lower-three},
\[
\E[N_n(\delta,r)]\ \ge\ \frac{c}{n^2}\,\nu^{*\otimes n}(U_n)\,\exp\Big(n\,F(\nu^*,\tau)-C\eta\,n-Cn^{2/3}\Big),
\]
and~\eqref{eq:lower-point} follows by letting $n\to\infty$ and then $\eta\to0$.

\section{Complexity estimates near the transition: proof of Proposition~\ref{prop:sharpupper}}\label{Append:Shap}\label{append:shape}

Throughout this section, we assume \textbf{(A)} and $S\in C^8$ near $0$, and write $\sigma=1+\eps$ with $|\eps|\le\eps_*$, where $\eps_*\in(0,1)$ is fixed, $\beta=\sigma^2q$ and $g(q,\tau)=\inf_{\lambda\in\R}\Psi(q,\tau,\lambda)$. Unless stated otherwise, $C$ denotes a finite constant and $c$ a positive constant, which depend only on $S$ and may change from line to line. We use the coefficients $a_\rho$, $a_{\det}$ of~\eqref{eq:aeff} and the notation $k$, $p$, $b_c$, $b_m$ of~\eqref{eq:cases}. The proofs all use three upper bounds on $\Psi$, each obtained for an explicit multiplier $\lambda$, and listed below: a bound for large $\tau$ (Lemma~\ref{lem:largetau}), an expansion to second order (Lemma~\ref{lem:second-order}) and, in case (i), an expansion to third order when $\beta$ and $\tau$ are of order $\eps$ (Lemma~\ref{lem:window}). They are then combined to prove Proposition~\ref{prop:sharpupper}. Finally, as indicated in the main text, the statement of Theorem~\ref{thm:shape} for $\sigma<1$ relies on the same lemmas, and is proven hereafter.

\subsection{Three bounds on the dual function}
\begin{lemma}\label{lem:largetau}
There are $c_1>0$ and $M<\infty$ such that, for all $q>0$ and $\tau\in[0,\sigma^2]$,
\[
\Psi(q,\tau,0)\ \le\ \tau\,\big(\eps+M\beta-c_1\,\tau\big).
\]
Consequently, with $M_1=2\max(1,M)/c_1$,
\begin{equation}\label{eq:tau-large}
g(q,\tau)\ \le\ -c\,\eps^2\qquad\text{whenever }\tau\ge M_1(|\eps|+\beta).
\end{equation}
\end{lemma}

\begin{proof}
Let $Y\sim\mathcal N(0,\beta)$. By~\eqref{eq:Psi} and Jensen's inequality, $\Psi(q,\tau,0)\le\frac12\log\big(1+\tau\,\E[S'(Y)^2]\big)-\frac\tau{2\sigma^2}$. Since $S'(y)^2=1+4s_2y+O(y^2)$ near the origin and $S'$ is bounded, we have $S'(y)^2\le1+4s_2y+2My^2$ for all $y\in\R$, hence $\E[S'(Y)^2]\le1+2M\beta$. Using $\log(1+x)\le x$,
\[
\Psi(q,\tau,0)\ \le\ \tfrac12\log(1+\tau)+M\tau\beta-\frac\tau{2\sigma^2}.
\]
Since $\tau\le\sigma^2\le(1+\eps_*)^2$, we have $\frac12\log(1+\tau)\le\frac\tau2-c_1\,\tau^2$. Moreover $\frac12(1-\sigma^{-2})=\eps-\frac{\eps^2(3+2\eps)}{2(1+\eps)^2}\le\eps$. Hence
\[
\Psi(q,\tau,0)\ \le\ \tau\Big(\tfrac12(1-\sigma^{-2})+M\beta-{c_1}\,\tau\Big)\ \le\ \tau\,\big(\eps+M\beta-{c_1}\,\tau\big).
\]
We next prove~\eqref{eq:tau-large}. If $\tau\ge M_1(|\eps|+\beta)$, then $|\eps|+M\beta\le\frac{{c_1}}2\tau$, so $\eps+M\beta-{c_1}\,\tau\le-\frac{{c_1}}2\tau$. Since $g(q,\tau)\le\Psi(q,\tau,0)$, we get
\[
g(q,\tau)\ \le\ -\frac{{c_1}}2\,\tau^2\ \le\ -\frac{{c_1}}2M_1^2\,\eps^2 ,
\]
{which gives~\eqref{eq:tau-large}.}
\end{proof}

For the two expansions, we rewrite $\Psi$ in terms of the functions $D(y)=y^2-S(y)^2$ and $Q(y)=1-S'(y)^2$, which are small near the origin. Let $\lambda$ be such that $1+2\lambda\beta>0$, let $v=\beta/(1+2\lambda\beta)$ and $Y\sim\mathcal N(0,v)$. Since $e^{-y^2/(2\beta)-\lambda S(y)^2}=e^{-y^2/(2v)}\,e^{\lambda D(y)}$, the definition~\eqref{eq:Psi} reads
\begin{equation}\label{eq:reparam}
\Psi(q,\tau,\lambda)=-\tfrac12\log(1+2\lambda\beta)+\lambda q-\frac{\tau}{2\sigma^2}+\log\E\Big[\sqrt{1+\tau S'(Y)^2}\,e^{\lambda D(Y)}\Big].
\end{equation}
Since the square root is concave, $\sqrt{1+\tau S'^2}=\sqrt{1+\tau-\tau Q}\le\sqrt{1+\tau}\,(1-\alpha Q)\le\sqrt{1+\tau}\,e^{-\alpha Q}$ with $\alpha=\tau/(2(1+\tau))$.  With $U=\lambda D(Y)-\alpha Q(Y)$, the inequalities $e^w\le1+w+\frac12w^2e^{w_+}$ and $\log(1+x)\le x$ then give
\begin{equation}\label{eq:expbound}
\log\E\Big[\sqrt{1+\tau S'(Y)^2}\,e^{\lambda D(Y)}\Big]\ \le\ \tfrac12\log(1+\tau)+\E[U]+\tfrac12\,\E\big[U^2e^{U_+}\big].
\end{equation}

\begin{lemma}[Second order expansion]\label{lem:second-order}\label{cor:second-order}
There are $\beta_1\in(0,\eps_*]$ and $C<\infty$ such that, for all $|\eps|\le\beta_1$, $\beta\in(0,\beta_1]$ and $\tau\in[0,\sigma^2]$,
\begin{equation}\label{eq:second-order}
g(q,\tau)\ \le\ A(\eps,\beta)+C\big(|\eps|+\beta+\tau\big)^3,\qquad A(\eps,\beta):=(\eps-3a_{\det}\beta)_+^2-(\eps-3a_\rho\beta)^2 .
\end{equation}
\end{lemma}

\begin{proof}
Since $g(q,\tau)\le\Psi(q,\tau,\lambda)$ for every $\lambda$, it suffices to bound $\Psi$ for a well-chosen multiplier. We write $\lambda=u/\beta$ and $\omega=|\eps|+\beta+\tau$, expand $\Psi(q,\tau,u/\beta)$ to second order in $\omega$ for $|u|\le C(|\eps|+\beta)$, and then choose $u$. For $\beta_1$ small enough, $u$ is small, so $1+2\lambda\beta=1+2u$ is bounded from below and $v=\beta/(1+2u)\le C\beta$. We expand the terms of~\eqref{eq:reparam} and~\eqref{eq:expbound} in this order.

Since $\lambda q=u/\sigma^2$ and $\sigma^{-2}=1-2\eps+O(\eps^2)$, Taylor's formula gives
\[
-\tfrac12\log(1+2u)+\frac u{\sigma^2}-\frac\tau{2\sigma^2}+\tfrac12\log(1+\tau)=u^2-2\eps u+\tau\eps-\frac{\tau^2}4+O(\omega^3)
\]
and, for $y$ near the origin,
\[
Q(y)=-4s_2y+6a_{\det}y^2+c_Qy^3+R_Q(y),\qquad D(y)=-2s_2y^3+2a_\rho y^4+c_Dy^5+R_D(y),
\]
with $|R_Q(y)|\le Cy^4$ and $|R_D(y)|\le Cy^6$, and the values of $c_Q$ and $c_D$ play no role. Since $S$ and $S'$ are bounded, these two bounds hold for all $y\in\R$. The odd moments of $Y$ vanish, so
\[
\E[U]=6a_\rho\,\lambda v^2-6a_{\det}\,\alpha v+O\big(|\lambda|v^3+\alpha v^2\big)=6a_\rho\,u\beta-3a_{\det}\,\tau\beta+O(\omega^3),
\]
because $\lambda v^2=u\beta/(1+2u)^2$ and $\alpha v=\tau\beta/\big(2(1+\tau)(1+2u)\big)$.

We finally bound the last term of~\eqref{eq:expbound}. For all $y\in\R$ we have $|D(y)|\le C\min(y^2,|y|^3)$, $|Q(y)|\le C|y|$ and $Q(y)\ge-C$, hence $U_+\le C(|\lambda|Y^2+1)$ and $U^2\le C(\lambda^2Y^6+\alpha^2Y^2)$. For $\beta_1$ small enough, $|\lambda|v=|u|/(1+2u)$ is small enough that the Gaussian integrals $\E[Y^{2j}e^{C|\lambda|Y^2}]$, $j\le3$, are at most $Cv^j$. Therefore $\E[U^2e^{U_+}]\le C(\lambda^2v^3+\alpha^2v)\le C(u^2\beta+\tau^2\beta)$, which is $O(\omega^3)$.

Adding the three estimates,
\[
\Psi(q,\tau,\lambda)\ \le\ u^2-2\eps u+6a_\rho\,u\beta+\tau(\eps-3a_{\det}\beta)-\frac{\tau^2}4+C\omega^3 .
\]
The first three terms are $u^2-2u(\eps-3a_\rho\beta)$. They are minimal for $u=\eps-3a_\rho\beta$, which satisfies $|u|\le C(|\eps|+\beta)$, and then equal $-(\eps-3a_\rho\beta)^2$.
The next two are at most $(\eps-3a_{\det}\beta)_+^2$, since $\tau x-\tau^2/4\le x_+^2$ for all $\tau\ge0$ and $x\in\R$.
\end{proof}

In case (i), we have $a_\rho=a_{\det}=a$ and $A(\eps,\beta)=0$ for $\beta\le\eps/(3a)$, so the second-order bound is not sufficient and we expand one order further.

\begin{lemma}[Third order]\label{lem:window}
Assume that we are in case (i), and let $K>0$ and $T_0>0$. There are $\eps_1>0$ and $C<\infty$, depending only on $S$, $K$ and $T_0$, such that for all $0<\eps\le\eps_1$ and all $q$, $\tau$ with $b=\beta/\eps\le K$ and $T=\tau/\eps\le T_0$,
\begin{equation}\label{eq:window}
g(q,\tau)\ \le\ 12a^2b^2(1-3ab)\,\eps^3+C\eps^4 .
\end{equation}
\end{lemma}
\begin{proof}
We use the multiplier of Lemma~\ref{lem:second-order}, which is here $\lambda=(1-3ab)/b$. Let $m=1-3ab$, which belongs to $[1-3aK,1]$, so that $\lambda\beta=\eps m$ and $v=\eps b/(1+2\eps m)$. For $\eps_1$ small enough,~\eqref{eq:reparam} and~\eqref{eq:expbound} apply as in the proof of Lemma~\ref{lem:second-order}, and
\begin{equation}\label{eq:window-scales}
v\le C\eps,\qquad|\lambda|v\le C\eps,\qquad\alpha\le C\eps .
\end{equation}
We first estimate $\E[U]$. Since $s_2=0$ and $S\in C^8$ near $0$,
\begin{align*}
Q(y)&=6ay^2-8s_4y^3-(9a^2+10s_5)y^4+c'_Qy^5+R_1(y),\\
D(y)&=2ay^4-2s_4y^5-(a^2+2s_5)y^6+c'_Dy^7+R_2(y),
\end{align*}
with $|R_1(y)|\le Cy^6$ and $|R_2(y)|\le Cy^8$ for all $y\in\R$. With $P_1=6av-3(9a^2+10s_5)v^2$ and $P_2=6av^2-15(a^2+2s_5)v^3$, we get $\E[U]=\lambda P_2-\alpha P_1+O\big(|\lambda|v^4+\alpha v^3\big)$, and the error is at most $C\eps^4$ by~\eqref{eq:window-scales}.

We next bound the last term of~\eqref{eq:expbound}. The expansions above give $|D(y)|\le Cy^4$ and $|Q(y)|\le Cy^2$ for all $y\in\R$, so $U^2\le C(\lambda^2Y^8+\alpha^2Y^4)$, and $U_+\le C(|\lambda|Y^2+1)$ as before. By~\eqref{eq:window-scales}, $\E[U^2e^{U_+}]\le C(\lambda^2v^4+\alpha^2v^2)\le C\eps^4$.

Inserting these two estimates in~\eqref{eq:reparam} and~\eqref{eq:expbound},
\begin{equation}\label{eq:Fwindow}
\Psi(q,\tau,\lambda)\ \le\ -\tfrac12\log(1+2\eps m)+\frac{\eps m}{\sigma^2}-\frac{\eps T}{2\sigma^2}+\tfrac12\log(1+\eps T)
-\alpha\,P_1+\lambda\,P_2+C\eps^4.
\end{equation}

We next expand the right-hand side of~\eqref{eq:Fwindow} in powers of $\eps$, with $v=\eps b/(1+2\eps m)$ and $\alpha=\eps T/(2(1+\eps T))$, uniformly for $b\le K$ and $T\le T_0$. A symbolic computation on Wolfram Mathematica gives, with $T^*=2(1-3ab)$,
\[
\Psi(q,\tau,\lambda)\ \le\ -\frac{\eps^2}4\big(T-T^*\big)^2+\eps^3G_3(b,T)+C\eps^4 ,
\]
where $G_3$ is the polynomial
\begin{multline}\label{eq:G3}
G_3(b,T)=\frac{T^3}6+3ab\,T^2+\Big(6ab-\frac32-\frac92a^2b^2+15s_5b^2\Big)T\\
+\frac53-21ab+93a^2b^2-135a^3b^3-30s_5b^2+90as_5b^3 ,
\end{multline}
which satisfies, independently of $s_5$,
\begin{equation}\label{eq:G3ridge}
G_3(b,T^*)=12a^2b^2(1-3ab) .
\end{equation}

It remains to remove the dependence on $T$. Let $d=T-T^*$. Since $G_3$ is a polynomial and $(b,T)$ stays in a bounded set, $G_3(b,T)\le G_3(b,T^*)+C|d|$. Moreover $-\frac14\eps^2d^2+C\eps^3|d|\le C^2\eps^4$ for all $d$. We conclude using~\eqref{eq:G3ridge}.
\end{proof}

\subsection{Proof of Proposition~\ref{prop:sharpupper}}

We first prove~\eqref{eq:local-profile-upper} for $\beta\le\beta_0$, in cases (i) and (ii). If $\tau\ge M_1(\eps+\beta)$, then $g(q,\tau)\le-c\,\eps^2$ by~\eqref{eq:tau-large}. We therefore assume $\tau\le M_1(\eps+\beta)$, and we take $\beta_0$ and $\eps_0$ at most equal to the constant $\beta_1$ of Lemma~\ref{lem:second-order}, which then applies.

We first express $A(\eps,\beta)$ in the two cases. In case (ii), since $x_+^2\le x^2$ and by~\eqref{eq:aeff},
\begin{equation}\label{eq:parabola}
A(\eps,\beta)\ \le\ (\eps-3a_{\det}\beta)^2-(\eps-3a_\rho\beta)^2\ =\ s_2^2\,\beta\Big(\eps-\frac\Delta4\,\beta\Big)\ =\ \eps^2p(b).
\end{equation}
In case (i), $a_\rho=a_{\det}=a$ and $A(\eps,\beta)=-(3a\beta-\eps)_+^2$.

Assume that $b\ge K$, that is $\eps\le\beta/K$. Since $K>b_c$, the two expressions above give $A(\eps,\beta)\le-c\,\beta^2$, with $c=s_2^2(\Delta/4-1/K)$ in case (ii) and $c=(3a-1/K)^2$ in case (i). Moreover $\eps+\beta+\tau\le C\beta$. Lemma~\ref{lem:second-order} then gives $g(q,\tau)\le-c\,\beta^2+C\beta^3$, which is at most $-\frac c2\beta^2\le-\frac c2K^2\eps^2$ for $\beta\le\beta_0$, with $\beta_0$ small enough.

Assume now that $b\le K$. Then $\tau\le T_0\eps$ with $T_0=M_1(1+K)$, and $\eps+\beta+\tau\le C\eps$. In case (ii), Lemma~\ref{lem:second-order} and~\eqref{eq:parabola} give $g(q,\tau)\le\eps^2p(b)+C\eps^3$. In case (i), Lemma~\ref{lem:window} applied with these values of $K$ and $T_0$ gives $g(q,\tau)\le\eps^3p(b)+C\eps^4$ for $\eps\le\eps_0$, with $\eps_0$ small enough.

We now assume that \textbf{(A$'$)} also holds and $s_3<0$, so that we are in case (i) with $a=-s_3$, and extend the bound to $\beta\ge\beta_0$. Let $\eps\le\min(\eps_0,\beta_0/K)$, so that $\beta\ge\beta_0$ implies $b\ge K$, and it suffices to show that $g(q,\tau)\le-c\,\eps^2$ for $\beta\ge\beta_0$. Assumption \textbf{(A$'$)} implies that there is $c_0\in(0,1)$ such that
\begin{equation}\label{eq:sat}
S(y)^2\le y^2\big(1-c_0\min(y^2,1)\big)\qquad\text{for all }y\in\R .
\end{equation}
Near the origin this follows from $S(y)^2=y^2-2ay^4+O(|y|^5)$ with $a>0$, and away from the origin from $|S'|\le1$ and the boundedness of $S$, which give $\sup_{|y|\ge y_0}S(y)^2/y^2<1$ for every $y_0>0$ (the strict inequality comes from $a>0$ that implies that $|S(y)|<|y|$ on some compact). 

We bound $\Psi$ for a multiplier $\lambda=-\theta/q$, where $\theta>0$ is a constant. Let $Y=\sqrt\beta Z$, so that $Y^2/q=\sigma^2Z^2$. By~\eqref{eq:sat}, and since $\min(\beta Z^2,1)\ge\min(\beta_0,1)\min(Z^2,1)$ for $\beta\ge\beta_0$,
\[
\frac{S(Y)^2}q\ \le\ \sigma^2W,\qquad W=Z^2\big(1-\gamma\min(Z^2,1)\big),\quad\gamma=c_0\min(\beta_0,1),
\]
and the variable $W$ depends neither on $q$ nor on $\sigma$. Moreover $|S'|\le1$ gives $\sqrt{1+\tau S'(Y)^2}\le\sqrt{1+\tau}$, and $\frac12\log(1+\tau)-\frac\tau{2\sigma^2}\le\kappa(\sigma)$, as in the proof of Corollary~\ref{cor:kappa}. Therefore
\begin{equation}\label{eq:far}
\Psi(q,\tau,-\theta/q)\ \le\ \kappa(\sigma)+\phi(\theta,\sigma),\qquad \phi(\theta,\sigma)=\log\E\big[e^{\theta(\sigma^2W-1)}\big].
\end{equation}
We next choose $\theta$. Since $0\le W\le Z^2$, the function $\phi$ is finite and continuous for $\theta\sigma^2<\frac12$, and differentiable in $\theta$. We have $\phi(0,1)=0$ and $\partial_\theta\phi(0,1)=\E[W]-1=-\gamma\,\E[Z^2\min(Z^2,1)]<0$, so there is $\theta_0>0$ such that $\phi(\theta_0,1)<0$. Since $\phi(\theta_0,\sigma)\to\phi(\theta_0,1)$ and $\kappa(\sigma)\to0$ as $\eps\to0$, the right-hand side of~\eqref{eq:far} at $\theta=\theta_0$ is at most $\frac12\phi(\theta_0,1)$ for $\eps$ small enough. This negative constant is at most $-c\,\eps^2$, which proves the bound for $\beta\ge\beta_0$.

The last statement of the proposition follows from~\eqref{eq:D}, since $\Sigma(1+\eps)$ is the supremum of $g(q,\tau)$ over $q>0$ and $\tau\in[0,\sigma^2]$, and $p\le p(b_m)=(\frac23)^4$.

\subsection{Theorem~\ref{thm:shape} below the transition}

\begin{proof}[Proof of Theorem~\ref{thm:shape}, below the transition]
Assume that we are in case (i) or (ii), and let $\sigma=1-\eta$ with $\eta>0$, that is $\eps=-\eta$. By Proposition~\ref{prop:window}, it suffices to find $r_0<\bar s$ such that, for $\eta$ small enough, $g(q,\tau)\le-c\,\eta^2$ for all $q\le r_0$ and all $\tau\in[0,\sigma^2]$.

If $\tau\ge M_1(\eta+\beta)$, this is~\eqref{eq:tau-large}. Assume now that $\tau\le M_1(\eta+\beta)$, and that $\eta$ and $\beta$ are at most equal to the constant $\beta_1$ of Lemma~\ref{lem:second-order}. We bound $A(-\eta,\beta)$. Let $a_-=\max(-a_{\det},0)$. In case (i) we have $a_\rho=a_{\det}>0$, and in case (ii) both quantities $a_\rho-a_{\det}$ and $a_\rho+a_{\det}$ are positive by~\eqref{eq:aeff}. In both cases $0\le a_-<a_\rho$. Since $(-\eta-3a_{\det}\beta)_+\le3a_-\beta$,
\[
A(-\eta,\beta)\ \le\ 9a_-^2\beta^2-(\eta+3a_\rho\beta)^2\ \le\ -\eta^2-9\big(a_\rho^2-a_-^2\big)\beta^2\ \le\ -c\,(\eta+\beta)^2 .
\]
Since $\eta+\beta+\tau\le C(\eta+\beta)$, Lemma~\ref{lem:second-order} then gives $g(q,\tau)\le-c\,(\eta+\beta)^2+C(\eta+\beta)^3$, which is at most $-\frac c2\eta^2$ for $\eta+\beta$ small enough. We take $r_0$ and $\eta$ small enough for these conditions to hold when $q\le r_0$.
\end{proof}
\end{appendix}

\begin{acks}[Acknowledgments]
I wish to warmly acknowledge Gilles Wainrib and Tanguy Cabana for our early discussions, back in 2016, during
our first attempts to advance this problem. These intense and fun discussions fostered my interest in it, and it has been a pleasure 
to think about these questions together! I am also grateful to Jakob Stubenrauch and Alexander van Meegen for their kindness,
for taking the time to discuss their approach with me in a collegial and friendly manner, and for their heroic paper with their
collaborators~\cite{Stubenrauch}, which inspired this work. I am also indebted to Kre\v{s}imir Josi\'c, Kevin Bassler and Nimrod Sherf for 
their kind invitation and our stimulating discussions during my visit to Houston, which reignited my interest in these questions! 
\end{acks}

\section*{Statement on AI use}
This research was developed using the assistance of Anthropic Claude (Fable 5.2), hereafter Claude. Starting from an early and incomplete set of notes from a decade ago, I used Claude to search for newer references on complexity and random matrices that would unlock the proof. The use of this tool was particularly valuable when I was searching for alternative methods to estimate the determinant of the Jacobian that would not rely on the spectrum itself. After a process of iterative prompts and interactions on this question, this search led to the statement and a first proof of Theorem~\ref{thm:C}. Claude was also used iteratively to validate, correct or refine the different versions of statements and proofs throughout the development of this paper. The Mathematica code to estimate the asymptotic expansions for the complexity was also originally developed by Claude. Claude was also used for global reorganizations of the text or changing overlapping notations. Multiple times, I prompted Claude to generate, with an independent agent, a report on the accuracy of the statements and proofs and the quality of the text, and these reports were very useful to improve the manuscript and refine the results. I checked, corrected and rewrote all the statements, text and proofs that were delivered as an output of Claude and verified the Mathematica code. I take full responsibility for the content.

\end{document}